\documentclass[pdflatex,sn-mathphys-num]{sn-jnl}

\usepackage{graphicx}%
\usepackage{multirow}%
\usepackage{amsmath,amssymb,amsfonts}%
\usepackage{amsthm}%
\usepackage{mathrsfs}%
\usepackage[title]{appendix}%
\usepackage{xcolor}%
\usepackage{textcomp}%
\usepackage{manyfoot}%
\usepackage{booktabs}%
\usepackage{algorithm}%
\usepackage{algorithmicx}%
\usepackage{algpseudocode}%
\usepackage{listings}%
\usepackage[shortlabels]{enumitem}
\usepackage{tikz-cd}
\usepackage{natbib}
\usepackage[utf8]{inputenc}
\usepackage[T1]{fontenc}
\usepackage{textcomp}
\usepackage{stmaryrd}
\usepackage{extarrows}

\DeclareMathOperator*{\argmin}{argmin}

\newcommand{\wt}[1]{\widetilde{#1}}
\newcommand{\dd}{\mathrm{d}}
\renewcommand{\t}{\mathrm{t}}

\renewcommand{\ker}{\mathrm{ker}}

\newcommand{\gl}{g^L}
\newcommand{\gm}{g^M}
\newcommand{\gq}{g^Q}
\newcommand{\gltt}{\gl_{\b \b}}
\newcommand{\glte}{\gl_{\b \n}}
\newcommand{\glet}{\gl_{\n \b}}
\newcommand{\glee}{\gl_{\n \n}}
\newcommand{\gleen}{[\glee]^{-1}}

\newcommand{\gqte}{\gq_{\b \n}}

\newcommand{\gqee}{\gq_{\n \n}}
\newcommand{\gqeen}{[\gqee]^{-1}}
\newcommand{\gmtt}{\gm_{\b \b}}
\newcommand{\gmte}{\gm_{\b \n}}
\newcommand{\gmet}{\gm_{\n \b}}
\newcommand{\gmee}{\gm_{\n \n}}
\newcommand{\gmeen}{[\gmee]^{-1}}
\newcommand{\wg}{\wt{g}}

\newcommand{\gh}{\gamma_{\HH}}
\newcommand{\gv}{\gamma_{\V}}
\newcommand{\gp}{\gamma_{p}}

\newcommand{\C}{\mathcal{C}}
\newcommand{\V}{V}
\newcommand{\VV}{\mathcal{V}}
\newcommand{\HH}{H}
\newcommand{\HHH}{\mathcal{H}}
\newcommand{\Om}{\Omega}
\newcommand{\Omi}{\Om^{-1}}
\newcommand{\M}{\mathcal{M}}
\newcommand{\G}{\Gamma}
\newcommand{\XX}{\mathfrak{X}}
\newcommand{\OO}{\Omega^1}
\newcommand{\PP}{\mathcal{P}}
\newcommand{\W}{\mathcal{W}}
\newcommand{\B}{\Theta}
\newcommand{\A}{\mathcal{B}}
\newcommand{\N}{\mathcal{E}}
\newcommand{\NN}{\mathcal{Z}}
\newcommand{\Z}{\mathcal{G}}
\newcommand{\R}{\mathbb{R}}
\newcommand{\PO}{\mathcal{P}}
\renewcommand{\O}{\mathcal{W}}

\renewcommand{\th}{\widetilde{\h}}
\renewcommand{\d}{\delta}

\newcommand{\db}{\d \b}
\newcommand{\dn}{\delta \n}
\newcommand{\hn}{\hat{\n}}
\newcommand{\hb}{\hat{\b}}
\newcommand{\hz}{\hat{\z}}
\newcommand{\pz}{\p_{\z}}
\newcommand{\bz}{\b_{\z}}
\newcommand{\rz}{r_{\z}}
\newcommand{\qz}{q_{\z}}
\newcommand{\Hz}{\HHH_{\z}}
\renewcommand{\b}{\theta}
\newcommand{\n}{\eta}
\newcommand{\z}{z}
\newcommand{\wz}{\wt{z}}
\newcommand{\y}{y}
\newcommand{\w}{w}

\newcommand{\p}{p}
\newcommand{\po}{\p_0}
\renewcommand{\o}{\omega}
\newcommand{\m}{m}

\newcommand{\DL}{\mathcal{D}_L}
\newcommand{\DM}{\mathcal{D}^M}

\newcommand{\dimb}{\textrm{dim}_{\b}}
\newcommand{\dimn}{\textrm{dim}_{\n}}
\newcommand{\dimm}{\textrm{dim}_{m}}
\newcommand{\Cp}{C^{\infty}(\PO)}
\newcommand{\ca}{\nabla}
\newcommand{\cm}{\nabla^{\M}}
\newcommand{\K}{K}
\newcommand{\E}[1]{\mathbb{E}_{#1}}
\renewcommand{\P}{\Psi}
\newcommand{\Por}{\P^{\text{orth}}}
\newcommand{\Po}{\Phi}
\newcommand{\Pe}{\P^{\text{exact}}}
\newcommand{\h}{h}
\newcommand{\wC}{\wt{C}}
\newcommand{\wL}{\wt{L}}
\newcommand{\wH}{\wt{\HH}}
\newcommand{\wh}{\wt{\h}}
\newcommand{\wPor}{\wt{\P}^{\text{orth}}}

\theoremstyle{thmstyleone}%
\newtheorem{theorem}{Theorem}[section]
\newtheorem*{theorem*}{Theorem}
\newtheorem*{definition*}{Definition}
\newtheorem{definition}[theorem]{Definition}
\newtheorem{proposition}[theorem]{Proposition}%
\newtheorem{lemma}[theorem]{Lemma}%
\newtheorem{corr}[theorem]{Corollary}%

\theoremstyle{thmstyletwo}%
\newtheorem{example}[theorem]{Example}%
\newtheorem{remark}[theorem]{Remark}
\newtheorem*{remark*}{Remark.}%

\theoremstyle{thmstylethree}%

\numberwithin{equation}{section}

\begin{document}

\title{Information Geometry of Neyman Orthogonality: Finite Displacements and Higher-Order Structure in Double/Debiased Machine Learning}


\author*[1,2]{\fnm{Dimitri} \sur{Loutchko}}
\email{dimitri.loutchko@gmail.com}

\author*[1,3]{\fnm{Ayaka} \sur{Sakata}}


\affil[1]{\orgdiv{Center for Interdisciplinary AI and Data Science}, \orgname{Ochanomizu University}, \orgaddress{\street{2-1-1 Otsuka}, \city{Bunkyo-ku}, \postcode{112-8610}, \state{Tokyo}, \country{Japan}}}

\affil[2]{\orgdiv{Institute of Industrial Science}, \orgname{The University of Tokyo}, \orgaddress{\street{4-6-1, Komaba}, \city{Meguro-ku}, \postcode{153-8505}, \state{Tokyo}, \country{Japan}}}

\affil[3]{\orgdiv{Information Statistical Mechanics and Dynamics Team}, \orgname{RIKEN Center for Advanced Intelligence Project}, \orgaddress{\city{Chuo-ku}, \state{Tokyo}, \country{Japan}}}






\abstract{
Debiasing techniques are central to semiparametric inference, particularly when nuisance parameters are estimated using machine learning. Double/debiased machine learning provides a framework for such inference through Neyman orthogonalization of estimating scores.
We develop an information-geometric foundation for Neyman orthogonalization by treating scores as covector fields and evaluating them along horizontal lifts of target directions.
For Hessian geometries induced by likelihood functions or moment conditions, the dually flat structure naturally describes the horizontal foliation and decouples finite target and nuisance displacements.
We derive exact score-transport and finite-displacement identities, showing how the Amari–Chentsov tensor controls higher-order nuisance sensitivity and finite estimation errors.
We further characterize exact Neyman orthogonality away from the truth and propose three approaches to achieve it: correcting the score, deforming the underlying potential, and algebraically adjusting the weighting tensor in moment-based models.
Finally, we extend the analysis to general moment-induced geometries, which need not be dually flat.
Although horizontal lifts and finite-displacement identities remain available, an additional defect term couples target and nuisance displacements.
Our results clarify the geometry underlying Neyman orthogonalization and provide a foundation for developing and analyzing new debiasing methods.
}




\maketitle

\tableofcontents

\section{Introduction}

Semiparametric inference concerns the estimation of a finite-dimensional target parameter in the presence of high-dimensional or infinite-dimensional nuisance parameters.
Semiparametric models arise in causal inference, econometrics, and other statistical problems where the principal object of interest is a structural parameter or a functional of the data-generating distribution, rather than the distribution itself \cite{BickelKlaassenRitovWellner1993,Robinson1988,Newey1994}.
The flexibility of semiparametric models comes at a cost: estimating nuisance functions can introduce bias and complicate uncertainty quantification for the target \cite{RobinsRotnitzkyZhao1994,cox1987parameter,Tsiatis2006}.
The use of modern machine-learning algorithms for nuisance estimation makes this issue particularly acute.
Regularization and model selection can produce estimators with substantial bias, while nuisance functions may converge at rates slower than the parametric rate \cite{BelloniChernozhukovHansen2014,NingLiu2017}.
These issues can be controlled by Neyman orthogonalization \cite{Neyman1959}: an estimating equation is constructed so that its expectation is stationary, to first order, under nuisance perturbations at the true parameter.
Based on this, double/debiased machine learning (DML) combines orthogonal scores with sample splitting and cross-fitting to permit flexible nuisance learning while retaining asymptotically valid inference \cite{chernozhukov2018double}.
More generally, orthogonal moment functions can be constructed for semiparametric and generalized method-of-moments (GMM) problems \cite{ChernozhukovEtAl2022}.\\

A rapidly expanding literature develops the statistical and algorithmic consequences of this principle.
Higher-order orthogonality has been investigated as a means of reducing sensitivity to nuisance errors \cite{MackeySyrgkanisZadik2018}, while orthogonal random forests extend the approach to heterogeneous effects and conditional moment problems \cite{OprescuSyrgkanisWu2019}.
Automatic debiasing methods learn the Riesz representers that enter the correction term \cite{ChernozhukovNeweySingh2022,ChernozhukovNeweyQuintasSyrgkanis2022} and nonasymptotic results quantify the second-order effect of nuisance estimation on statistical learning and inference \cite{FosterSyrgkanis2023,ChernozhukovNeweySingh2023}.
Recent developments also investigate the role of algorithmic stability as an alternative to sample splitting, model averaging for nuisance estimation, and the use of Bregman losses in learning Riesz representers \cite{ChenSyrgkanisAustern2022,AhrensHansenSchafferWiemann2025,Kato2026,AhrensEtAl2026}.\\

The orthogonality underlying these constructions has a natural geometric interpretation.
It is well known that in likelihood-based models, efficient-score corrections correspond to orthogonal projections relative to an information metric, and that the dually flat structure of a statistical manifold provides a natural geometry for separating target and nuisance directions \cite{KumonAmari1984Nuisance,AmariKumon1988Estimating,AmariKawanabe1997,Amari2001,amari2000methods}.
In this article, we work out the geometry underlying Neyman orthogonalization techniques.
The main insight that we develop and leverage is that the orthogonalization of a score function is not a modification of the function itself but a change into a coordinate system which naturally decouples target and nuisance direction.
In order to see this, we note that scores are naturally covector fields on the probability manifold\footnote{The pairing of the score as a covector field with a vector field gives the action of the score along the respective parameter directions.}, and that a score used for target estimation is given by the target components of the covector field, cf. Section \ref{sec:Neyman orthogonality}.
However, these target components are not canonical but depend on the choice of a horizontal lift of the target tangent vectors.
We show that the horizontal lift with respect to the Hessian metric induced by a (negative) likelihood function or moment conditions yields the correct horizontal target components for which the induced score satisfies Neyman orthogonality\footnote{
For comparison, the non-orthogonalized score is obtained when the (finite-dimensional) probability manifold is equipped with the Euclidean metric.
}.
Hence, in geometric terms, Neyman orthogonalization is nothing but the application of the adjoint horizontal lift to a score covector field.
This is developed in Section \ref{sec:l_induced_scores}, where we also recall the standard fact that the horizontal foliation admits the mixture coordinate system of primal target coordinates and dual nuisance coordinates as the natural coordinate system and present that Neyman orthogonalization is canonical in this mixed coordinate system.
In Section \ref{sec:m_induced_scores}, we then show how to extend the orthogonalization via adjoint horizontal lifts to moment-based estimation.
Thereby, we distinguish between the estimation based on the quadratic criterion as a likelihood function, which is a special case of the geometry from Section \ref{sec:l_induced_scores}, and estimation based on a moment-sensitivity metric which is mathematically more natural but does not admit a mixed coordinate system in general.
The orthogonalized scores obtained from the two geometries agree at the truth to first order but differ away from it.\\

\begin{figure}[H]
\centering
\includegraphics[width=0.9\textwidth]{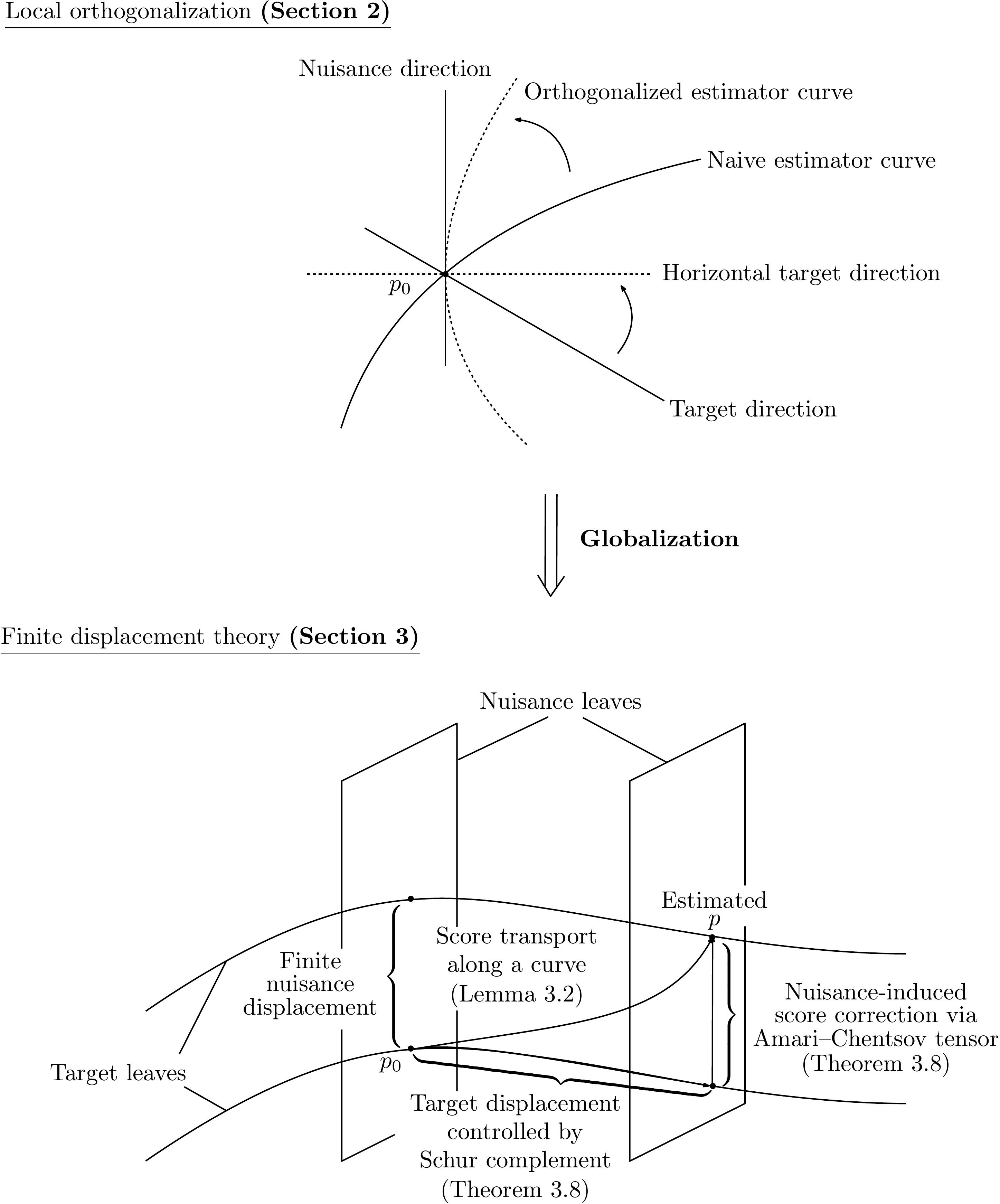}
\caption{{\bf Illustration of the geometric intuition formalized in this article.}
Upper panel:
the standard theory of Neyman orthogonalization is recast in differential geometric language:
A horizontal lift of the target parameter direction yields a score (by its adjoint action) which eliminates first-order nuisance contribution into the target estimation.
Lower panel: The global theory is based on the fact that the horizontal target direction admits a global coordinate which leads to a foliation of the probability space by horizontal target leaves and vertical nuisance leaves.
This allows to quantify the effects of a finite nuisance displacement on the target estimation error:
It is controlled horizontally by a Schur complement and vertically by the Amari-Chentsov tensor, yielding an information geometric decoupling of the estimation.
}\label{fig0}
\end{figure}

The infinitesimal theory at the truth in Section \ref{sec:infinitesimal} should be understood as a geometric exploration and reformulation of the theory from \cite{chernozhukov2018double}, and not as a novel contribution.
Yet, this reformulation is what allows us to find a natural formulation of a global theory of Neyman orthogonalization in Section \ref{sec:globalization}.
The mixed coordinate system is (mixed) affine for the dually flat structure of the probability manifold which allows us to identity target and nuisance tangent vectors with points on the manifold away from the truth and therefore to construct a finite displacement theory based on the insights of the infinitesimal theory.
We use the quantification of the transport of the score covector in terms of the Amari-Chentsov tensor in Lemma \ref{lemma:Por_evolution} as our main tool.
Based on this, we derive local higher-order Neyman orthogonalization techniques in Section \ref{sec:higher_order_orth}.
We then move to the global theory and derive finite displacement identities for the target estimator in Theorems \ref{thm:displacement_1} and \ref{thm:displacement_2}, which rely on the global decoupling of target and nuisance directions.
We quantify exact global Neyman orthogonality in Lemma \ref{lemma:global_orthogonality}, Section \ref{sec:global_Neyman} based on the vanishing of the Amari-Chentsov tensor and propose approaches to deformations of the geometry to achieve exact global orthogonality:
In Proposition \ref{prop:orthogonality_Psi} we construct a modification of the Neyman orthogonalized score in order to compensate for the contribution of the Amari-Chentsov tensor, which is in the spirit of the classical orthogonalization procedure where the score is modified based on Riemannian metric tensor.
In Proposition \ref{prop:L_deformation} the underlying geometry is deformed through appropriate corrections of the likelihood function.
In Proposition \ref{prop:Om_deformation}, we treat the special case of the geometry based on quadratic criterion and provide an algebraic condition on the moment-weighting tensor which implies exact global Neyman orthogonality.
We also discuss the applied perspective, whereby the constructions in the three global orthogonalization approaches correspond to learning a correction tensor, solving a differential equation for a correction to the likelihood function, and solving an algebraic equation for a weighting tensor.
Finally, in Section \ref{sec:global_m}, we discuss general moment-induced geometries, which need not admit a dually flat structure.
While the fundamental horizontal–vertical decomposition and finite-displacement identities remain applicable, they acquire additional correction terms arising from the coupling between target and nuisance parameters which are quantified by a defect tensor.
The geometric intuition is summarized in Figure \ref{fig0}.\\

In Section \ref{sec:perspectives}, we discuss possible extensions of this work regarding a thorough treatment of the geometry based on empirical estimation as well as the technical hurdles in extending the theory to infinite-dimensional nuisance parameter spaces.
The latter point deserves particular attention:
While many aspects of infinite-dimensional information geometry are well-developed, a coherent treatment of the combined methods used in this work would pose significant analytical challenges and impair the readability of the text with respect to the separation between technical details and general ideas.
For this reason, we chose to deal with the finite-dimensional case which does not require heavy analytical machinery and is preferable when presenting ideas and concepts.
However, we emphasize that - at least on a formal level - the ideas developed here are transferable to the infinite-dimensional setting \cite{nagaoka2026differential,akaho2025information,cheng2026approach}.\\

This work provides a geometric basis for debiasing and orthogonalization techniques, with a focus on future applications in machine learning.
It has potential use for the analysis of error and bounds in finite estimation, and opens the doors for further convex analytic as well as physics-based investigations.
This perspective complements recent information-geometric approaches to generalized estimation and Bregman-based debiasing \cite{vos2025generalized,Kato2026}.

\subsection{Shortcut to the main results}

For the reader who wishes to briefly survey our main results, we recommend the following road-map as a shortcut (cf. Figure \ref{fig0}):
\begin{itemize}
    \item The classical formulas for the orthogonalized score are recovered in (\ref{eq:P_orth}) for likelihood-induced scores and in (\ref{eq:M_orth_explicit}) for the moment-induced score.
    They provide a natural starting point both for understanding the construction via horizontal lifts.
    \item Moving to the differential geometric point of view, covariant Neyman orthogonality is introduced in Definition \ref{def:covariant_Neyman}, and a geometric proof of the orthogonality of the scores (\ref{eq:P_orth}) and (\ref{eq:M_orth_explicit}) is given in Theorem \ref{thm:Neyman_L} and Lemma \ref{lemma:Neyman_M}.
    \item The main tool of the global theory is the transport Lemma \ref{lemma:Por_evolution}, which is used to analyze higher-order orthogonalization in Proposition \ref{prop:higher-order} and the central finite displacement theorem \ref{thm:displacement_2}.
    \item Global exact Neyman orthogonality is introduced in Definition \ref{def:Neyman_global}, and explored in Propositions \ref{prop:orthogonality_Psi}, \ref{prop:L_deformation}, and \ref{prop:Om_deformation}.
\end{itemize}

\subsection{Setup}  \label{sec:setup}

For our differential geometric notations, we refer to Appendix \ref{sec:geom_prelim}.
Section \ref{sec:cotangent} deals with first-order differential calculus and Section \ref{sec:connection} focuses on the higher-order differential geometry.

Our basic setup for the semiparametric inference is as follows.
Let $\PP \subset \mathcal{P}(\W)$, be a smooth probability manifold.
Here, $\W$ is a measurable space of outcomes, and $\mathcal{P}(\W)$ is the space of probability measures on it.
We use the standard semiparametric factorization of the probability manifold
\begin{align} \label{eq:phi}
     \PP \simeq \B \times \N
\end{align}
into target parameters $\b \in \B$ and nuisance parameters $\n \in \N$, i.e., each $\p \in \PP$ is identified with a pair $(\b,\n) \in \B \times \N$ and write $p = (\b,\n)$\footnote{
Note that this product structure simplifies the differential geometry and eases the notation.
In general, there is a (possibly nonlinear) coordinate map $\phi: \PP \longrightarrow \B \times \N$.
In that case, we choose to work exclusively on the product manifold $\B \times \N$, which we denote by $\PO$.
In this sense, we do not study the embedding of $\PO$ into $\mathcal{P}(\W)$.
}.
We fix a ground truth probability distribution $\po = (\b_0,\n_0)$.
Moreover, we write $\dimb$ and $\dimn$ for the dimensions of the respective parameters spaces.
We develop the mathematical theory thoroughly for the case that both $\dimb$ and $\dimn$ are finite and discuss the case of infinite dimensional spaces in Section \ref{sec:infinite}.
Currently, information geometry does not have sufficient analytical tools available to thoroughly treat the globalization of Neyman orthogonality in the infinite-dimensional setting.
However, on the formal level, our methods can be transferred and applied to the infinite-dimensional setting.

\section{Neyman orthogonality of scores induced by likelihood functions and moment conditions} \label{sec:infinitesimal}

In this section, we recover the Neyman orthogonalization of scores via differential geometric means.
We formally use the definitions given in \cite{chernozhukov2018double} but provide the natural geometric spaces and operations in terms of tensorial quantities and their behavior under covariant derivatives.
In Section \ref{sec:Neyman orthogonality}, we set up scores as differential 1-forms on the probability manifold and define covariant Neyman orthogonality.
In Section \ref{sec:l_induced_scores}, we deal with the case of likelihood-induced scores, provide the orthogonalization via horizontal lifts of target tangent vectors, and show that the mixed coordinate system of target and dual nuisance coordinates is canonical for the orthogonal score.
In Section \ref{sec:m_induced_scores}, we discuss the geometry induced by moment conditions.

\paragraph{Connection to earlier information geometric work on nuisance estimation and debiasing}
The approach presented in the following two subsections is closely related to classical work on nuisance-parameter orthogonality and the information geometry of statistical estimation \cite{cox1987parameter,amari1997estimating}. The relationship between statistical curvature and second-order estimation efficiency was investigated in \cite{Efron1975Curvature,Amari1982Curvatures}, while geometric information bounds and estimating functions in models with many nuisance parameters were developed in \cite{KumonAmari1984Nuisance}. Particularly relevant to our approach are the vector-bundle geometry of estimating functions with infinitely many nuisance parameters developed in \cite{AmariKumon1988Estimating}, the orthogonal nuisance parametrizations for approximate conditional likelihood inference studied in \cite{cox1987parameter}, and the geometry of semiparametric estimating functions based on dual parallel transport, orthogonal decompositions, and mixture-information curvature formulated in \cite{AmariKawanabe1997}. Our approach builds on closely related differential-geometric constructions, but focuses on their implications for Neyman orthogonalization and the construction of orthogonal scores, which subsequently form the basis for our analysis of higher-order effects and finite nuisance displacements.

\subsection{Score functions and Neyman orthogonality} \label{sec:Neyman orthogonality}
A vector of score functions $\psi(W;p)$ is a family of differential 1-forms of the probability manifold indexed by the space of outcomes $\O$:
\begin{align} \label{eq:psi_def}
    \psi : \O \longrightarrow \OO(\PO).
\end{align}
The expected score is obtained by taking the expectation with respect to the true probability distribution
\begin{align} \label{eq:expected_score}
    \P := \E{W \sim \po} [\psi(W;\cdot)] \in \OO(\PO),
\end{align}
i.e., $\P(p) = \E{W \sim \po} [\psi(W;p)] \in T^*_{p} \PO$.
The expected score is a differential 1-form on the probability manifold, which is required to vanish at the truth:
\begin{align} \label{eq:score_vanishing}
   \P(\po) = \E{W \sim \po} [\psi(W;\po)] = 0.
\end{align}
In this section we deal with the local infinitesimal geometry induced by target and nuisance displacements, and hence we fix target and nuisance vector fields $\chi, \xi \in \XX(\PO)$ which are of the form
\begin{align} \label{eq:chi_xi}
    \chi = \sum_i \chi^i(\b,\n) \frac{\partial}{\partial \b^i} \quad \text{and} \quad \xi = \sum_j \xi^j(\b,\n) \frac{\partial}{\partial \n^j}.
\end{align}
At a point $p = (\b,\n)$, we denote the respective tangent vectors by $\chi_p \in T_{\b} \B$ and $\xi_p \in T_{\n} \N$.
In \cite{chernozhukov2018double}, Neyman orthogonality is defined via Gateaux derivatives with respect to affine lines in the nuisance and target coordinates.
This corresponds to a flat connection $\ca$ in the $(\b,\n)$ coordinates, and we work with this convention in this article (see Appendix \ref{sec:connection} for more details).
Moreover, as usual in information and Hessian geometry, we assume that the connection is torsion-free \cite{amari2000methods,shima2007geometry,amari2016information}.\\

The canonical pairing $\langle \P, \chi \rangle$, cf. (\ref{eq:pairing_global}), is the scalar target sensitivity of the score with respect to $\chi$.
Neyman orthogonality at $p$ requires that this sensitivity is insensitive to infinitesimal changes in the nuisance parameter.
Potentially, this can be captured by the directional derivative $\xi_p \langle \P, \chi \rangle_p = 0$.
However, this term depends on the extension of $\chi_p$ around $p$, and is not a pointwise quantity:
Using the Leibniz rule (\ref{eq:Leibniz}), the directional derivative splits as
\begin{align}
    \xi \langle \P, \chi \rangle = \underbrace{\langle \ca_{\xi} \P, \chi \rangle}_{\text{change of score}} + \underbrace{\langle  \P, \ca_{\xi} \chi \rangle}_{\text{change of target direction}},
\end{align}
The term $\langle \ca_{\xi} \P, \chi \rangle$ captures the change of the score due to the nuisance displacement.
According to the discussion in Section \ref{sec:connection}, it is tensorial and thus $\langle \ca_{\xi} \P, \chi \rangle_p$ only depends on the tangent vectors $\chi_p$ and $\xi_p$.
The second term arises due to the change of the tangent direction upon nuisance displacement, and is not directly connected to the change of score.
Hence, we make the following definition:
\begin{definition}[Covariant Neyman orthogonality] \label{def:covariant_Neyman}
    The score $\psi(W,\b,\n)$ is Neyman orthogonal on $U \subset \PO$ iff for all $p \in U$ and all target vector fields $\chi$ and all nuisance vector fields $\xi$ the expected score satisfies
\begin{align} \label{eq:Neyman_tensor}
    \langle \ca_{\xi} \P, \chi \rangle_p = 0.
\end{align}
\end{definition}
By the above discussion, this definition depends only on the tangent vectors $\chi_p \in T_{\b}$ and $\xi_p \in \times T_{\n} \N$ at $p$, and Neyman orthogonality is the requirement for the restriction of the rank 2 tensor $\ca \P(p)$ to $T_{\b} \B \times T_{\n} \N$ to vanish identically for all $p \in U$.
At the truth, the vanishing condition (\ref{eq:score_vanishing}) gives $\langle  \P, \ca_{\xi} \chi \rangle_{\po} = 0$ and therefore covariant Neyman orthogonality is equivalent to the vanishing of $\xi \langle \P, \chi \rangle = 0$ at $\po$.
Moreover, for a flat connection $\ca$ in the $(\b,\n)$-coordinates and a nuisance-independent target field vector $\chi = \sum_i \chi^i(\b) \frac{\partial}{\partial \b^i}$, the term $\ca_{\xi} \chi$ vanishes, and
\begin{align}
    \xi \langle \P, \chi \rangle = \langle \ca_{\xi} \P, \chi \rangle
\end{align}
holds away from the truth.

\begin{remark}
    Throughout this article, we focus on the geometry induced by the expected score $\P$ and operations involving it, rather than the observation-indexed family of scores $\psi$.
    This is consistent with the usual formulation of Neyman orthogonality, which concerns the nuisance sensitivity of the expected score rather than that of individual scores.
    In statistical estimation, however, empirical estimating equations involving the observation-level scores $\psi$ must be solved.
    Consequently, orthogonalization procedures are typically formulated at the population level and subsequently implemented through corresponding transformations of the observation-level scores.
    Whenever we discuss operations on $\P$, we implicitly refer to their corresponding realization at the level of $\psi$, where applicable.
\end{remark}

\begin{remark}[Background on Neyman orthogonalization]
The principle of Neyman orthogonality goes back to Neyman's $C(\alpha)$-tests for composite hypotheses, in which the score for a parameter of interest is adjusted to remove its first-order sensitivity to nuisance parameters \cite{Neyman1959,Neyman1979}.
Related ideas subsequently became central to likelihood inference and semiparametric efficiency theory, through orthogonal parameterizations and the projection of target scores onto the orthogonal complement of nuisance tangent directions \cite{cox1987parameter,BickelKlaassenRitovWellner1993}.
They also underpin bias-corrected estimating equations in problems with missing data and other infinite-dimensional nuisance structures \cite{RobinsRotnitzkyZhao1994,AmariKawanabe1997}.
In high-dimensional inference, nuisance-orthogonal scores and post-regularization methods were developed to mitigate errors caused by variable selection and regularized estimation \cite{BelloniChernozhukovHansen2014,NingLiu2017}.
Double/debiased machine learning (DML) made this principle applicable to flexible nuisance estimators by combining Neyman-orthogonal moments with sample splitting and cross-fitting \cite{chernozhukov2018double}.
Subsequent developments include general constructions of locally robust moments for semiparametric and GMM problems, automatic estimation of Riesz-representer corrections, and finite-sample analyses of orthogonal inference and learning \cite{ChernozhukovEtAl2022,ChernozhukovNeweySingh2022,ChernozhukovNeweySingh2023,FosterSyrgkanis2023}.
A complementary line of research investigates higher-order orthogonality, for which several nuisance derivatives vanish at the truth, and fully orthogonal moments, whose expectations vanish for all admissible nuisance values \cite{MackeySyrgkanisZadik2018,BonhommeJochmansNeweyWeidner2026Moments,BonhommeJochmansWeidner2026Likelihood}.
\end{remark}

\subsection{Likelihood-induced orthogonal scores} \label{sec:l_induced_scores}

In this subsection we discuss scores which are given by the exterior derivative $\dd L$ of a likelihood function $L$, cf. Section \ref{sec:L_scores}.
Geometrically, the orthogonality condition (\ref{eq:Neyman_tensor}) is satisfied when $\Por$ is obtained by applying the adjoint of the horizontal lift to $\dd L$, where the lift is induced by the Hessian metric $\gl = \ca \dd L$.
We analyze this situation in Section \ref{sec:orth_via_h}, and prove Neyman orthogonality along the profile curve.
In Section \ref{sec:mixed_ccordinate system}, we show that mixed coordinate system of target coordinates and dual nuisance coordinates canonically induces the orthogonalization.

\subsubsection{Likelihood-induced scores} \label{sec:L_scores}

A negative likelihood function\footnote{
We choose to work with negative expected likelihood functions because instead of likelihood functions because of the expected negative likelihood function is convex which is compatible with the usual convention in information geometry.
}
\begin{align} \label{eq:l}
    l:  \W \rightarrow \Cp
\end{align}
yields the true parameters via the minimization
\begin{align} \label{eq:l_max}
    (\b_0,\n_0) = \argmin_{(\b,\n) \in \B \times \N} \E{W \sim \po} [l(W;\b,\n)]
\end{align}
of the expected (negative) likelihood
\begin{align}
    L(\b,\n) : = \E{W \sim \po} [l(W;\b,\n)].
\end{align}
The variational problem (\ref{eq:l_max}) implies the vanishing of $\dd L$ at the truth
\begin{equation} \label{eq:l_score_vanishing}
    0 = \dd L(\b_0,\n_0) = \E{W \sim \po} [\dd l(W;\b_0,\n_0)],
\end{equation}
whereby the commutativity of the exterior derivative and $\E{W \sim \po} [\cdot]$ holds under mild regularity conditions.
This leads to the definition of the likelihood-induced score as $ \psi(W;\b,\n) := \dd l(W;\b,\n)$ with the expected score
\begin{align}
    \P(\b,\n) &= \E{W \sim \po} [\psi(W;\b,\n)]  = \dd L(\b,\n) \\ &= \left( \dd_{\b} L(\b,\n), \dd_{\n} L(\b,\n) \right)^\t
   =  \left( \P_{\b}(\b,\n), \P_{\n}(\b,\n) \right)^\t.
\end{align}
Note that Equation (\ref{eq:l_score_vanishing}) is exactly the vanishing condition (\ref{eq:score_vanishing}) required from a score.\\

Locally at $(\b_0,\n_0)$, the expected likelihood $L(\b,\n)$ is strictly convex, and the geometry developed in the following holds within an open submanifold $U \subset \PO$ containing $(\b_0,\n_0)$.
Moreover, strong convexity is required for nondegeneracy of the geometric structures.
In particular, the tensor $\gl = \ca \dd L$ is a Riemannian metric in this case.
From now on we assume that $L(\b,\n)$ is globally strongly convex and remark that in the case of local convexity, the framework developed here can potentially be worked out globally by using the contact geometric formulation of information geometry \cite{nakajima2021dually}.

\subsubsection{Orthogonalization via horizontal lifts} \label{sec:orth_via_h}

For the expected score $\P(\b,\n) = \dd L(\b,\n)$, the coupling required to vanish by Neyman orthogonality is given by the mixed block $\glte$ of the Hessian metric $\gl$, cf. (\ref{eq:glte}):
\begin{align}
    \langle \ca_{\xi} \dd L, \chi \rangle_p = \langle \glte(\xi), \chi \rangle_p
\end{align}
for $\chi_p \in T_{\b} \B$ and $\xi_p \in T_{\n} \N$.
In general, this does not vanish.\\

The geometric idea to construct Neyman orthogonal scores at the truth is to construct a horizontal lift $\h(\chi_p)$ of the target tangent vector $\chi_p$ with respect to the Hessian metric $\gl$ which ensures that $\langle \ca_{\xi} \dd L, \h(\chi) \rangle_p = 0$ by definition.
Then, the Neyman orthogonal score $\Por$ is obtained by applying the adjoint operator $\h^*$ to $\dd L$, whereby Neyman orthogonality follows from the orthogonality of the lift, together with the vanishing condition $\dd L(\po) = 0$.
We now give the details of the construction and the explicit formula for the horizontal lift.\\

\noindent Consider the projection
\begin{align} \label{eq:pi}
    \pi: \PO \simeq \B \times \N \longrightarrow \B.
\end{align}
The vertical bundle associated to this projection\footnote{
We use the symbol $\dd$ both for the exterior derivative of functions and differential forms and for the differential (Jacobian) of smooth maps (for vector-valued maps the latter agrees with the componentwise exterior derivative).
} is
\begin{align} \label{eq:vertical_bundle}
    \V = \ker[\dd \pi].
\end{align}
It is a subbundle of $T \PO$, and it is precisely the bundle of nuisance tangent vectors: $\V_{p} = \left\{ (0,\xi) \in T_{\b} \B \oplus T_{\n} \N ~|~ \xi \in T_{\n} \N \right\}$, where $p = (\b,\n)$\footnote{
The nuisance vector fields $\xi$ defined in (\ref{eq:chi_xi}) are precisely the vertical vector fields $\xi \in \Gamma(\V)$.
}.
The horizontal bundle $\HH$ is the $\gl$-orthogonal complement of the vertical bundle $\V$, i.e., at each $p \in \PO$ we have the orthogonal decomposition
\begin{align}
    T_p \PO = \V_p \oplus_{\gl} \HH_p.
\end{align}
A horizontal lift of $\chi_{p} \in  T_{\b} \B$ is, by definition, the (unique) tangent vector $\h_p(\chi_p) \in T_p \PO$ which is orthogonal to $\V_p$ with respect to the Riemannian metric $g^L$, i.e., it is the (unique) section of $\pi$ into the horizontal bundle.
An explicit computation\footnote{
The horizontal lift at $p$ the is of the form $\h_p(\chi_p) = (\chi_p, C \chi_p)^\t \in T_{\b} \B \oplus T_{\n} \N$ where $C(p): T_{\b} \B \longrightarrow T_{\n} \N$ is required to satisfy
\begin{align}
    0 = \gl\left(
    \begin{pmatrix}
        0 \\
        \xi_p
    \end{pmatrix},
    \begin{pmatrix}
        \chi_p \\
        C \chi_p
    \end{pmatrix}
    \right) = \left\langle \left( \glet + \glee C \right) \chi, \xi \right\rangle_p
\end{align}
for all $\chi_p \in T_{\b} \B$ and $\xi_p \in T_{\n} \N$.
This implies the vanishing $ \glet + \glee C = 0$, and the nondegeneracy of the Riemannian metric yields uniquely $C = - \gleen \glet$.
} yields
\begin{align} \label{eq:horizontal_lift}
    \h_p(\chi_p) = \begin{pmatrix}
        \textrm{id}_{T_{\b} \B} \\
        - \gleen \glet
    \end{pmatrix} \chi_p.
\end{align}
The adjoint map $\h_p^*: T^*_p \PO \longrightarrow  T^*_{\b} \B $ is thus given by $\h_p^*(\o) =  \o_{\b} - \glte  \gleen \o_{\n}$ for $\o = (\o_{\b},\o_{\n})^\t \in T^*_{\b} \B \oplus T^*_{\n} \N$, where the adjunction $\glte = [\glet]^*$ was used\footnote{
We also use the composition with the canonical embedding $T^*_{\b} \B \longrightarrow T^*_p \PO$ and regard $\h^*_p: T^*_p \PO \longrightarrow  T^*_p \PO$ when necessary.
}.
In particular, we obtain the classical formula for the Neyman orthogonal score
\begin{align} \label{eq:P_orth}
   \Por := \h^*(\dd L) = \dd_{\b} L - \glte  \gleen \dd_{\n} L.
\end{align}
To provide more insight, we do not prove the orthogonality condition by computation of $\langle \ca_{\xi} \Por, \chi \rangle_{\po}$ based on the above explicit expression but by a geometrical argument based on the definition via the horizontal lift\footnote{
As in the case of differential forms, the covariant derivative $\ca \h$ can be defined via the Leibniz rule
\begin{align}
    \ca_X (\h(Y)) = (\ca_X \h)(Y) + \h (\ca_X Y).
\end{align}
We refer to \cite{tu2017differential}, Chapter 22, for a thorough treatment via $\textrm{Hom}$-bundles.
Also note that $\ca_X Y$ can be defined by identifying vector fields on $\B$ with their $\n$-independent extensions to $\PO$.
Moreover, a direct calculation using the Leibniz rule shows that
\begin{align}
    \ca \h^* = (\ca \h)^*.
\end{align}
}
\begin{multline} \label{eq:Neyman_test}
    \langle \ca_{\xi} \Por, \chi \rangle = \langle \ca_{\xi} \left(\h^*(\dd L)\right), \chi \rangle = \langle \h^* \ca_{\xi} \dd L, \chi \rangle +  \langle  (\ca_{\xi} \h^*) (\dd L), \chi \rangle = \\
    = \underbrace{\langle \ca_{\xi} \dd L, \h(\chi) \rangle}_{=0} + \langle \dd L, (\ca_{\xi} \h) (\chi) \rangle.
\end{multline}
The first term vanishes by construction of the horizontal lift.
The second term contains the covariant derivative of $\h$ along the nuisance direction $\xi$ which does not vanish in general.
However, at the truth, $\dd L$ vanishes and Neyman orthogonality follows
\begin{align}
    \langle \ca_{\xi} \Por, \chi \rangle_{\po} = \langle \dd L, (\ca_{\xi} \h) (\chi) \rangle_{\po} = \langle 0, (\ca_{\xi} \h) (\chi) \rangle_{\po} = 0.
\end{align}
This is a natural geometric reformulation of the classical Neyman orthogonalization.
In addition, by an extension of this argument, we obtain covariant Neyman orthogonality along the profile curve as follows.
For each $\b \in \B$, the nuisance fiber $\N_{\b} : = \pi^{-1}(\b)$ of the projection (\ref{eq:pi}) contains the unique stationary nuisance optimizer
\begin{align} \label{eq:hat_n}
    \bar{\n}(\b) := \argmin_{\n \in \N_{\b}} L(\b,\n)
\end{align}
which gives the profile curve\footnote{
Although the curve $\C$ is a submanifold of $\PO$ of dimension $\dimb$, we use the term ``curve'' in accordance with the literature.
} as
\begin{align}
    \C := \left\{ \left(\b, \bar{\n}(\b)\right) \right\} \subset \PO,
\end{align}
equipped with the profiled likelihood function $L_{\text{prof}}(\b):= L(\b,\bar{\n}(\b))$.
This curve is a central object in profile and semiparametric inference:
optimizing the nuisance parameter separately on each fiber reduces the full estimation problem to the target parameter estimation alone while, under suitable regularity conditions, retaining the efficient-score and efficient-information structure relevant for inference on $\B$ \cite{severini1992profile,murphy2000profile,royston2007profile}.\\

The profile curve is given by the section
\begin{align}
    s: \B \longrightarrow \PO, \quad \b \mapsto (\b, \bar{\n}(\b))
\end{align}
of the projection $\pi$ in (\ref{eq:pi}).
To conclude this section, we show that the profile curve is compatible with the geometry developed so far:
Geometrically, it is precisely the horizontal section of $\pi$ through $\po$.
Moreover, the Neyman orthogonality of the score $\Por =  \h^*(\dd L)$ holds on all of $\C$:
\begin{theorem} \label{thm:Neyman_L}
The section $s$ is horizontal through $\po$, i.e., its differential obeys
\begin{equation}
    \dd s = \h,
\end{equation}
and $s(\b_0) = (\b_0,\n_0)$ holds.
Moreover, the orthogonalized score $\Por$ obeys covariant Neyman orthogonality on all of $\C$, i.e.,
\begin{align}
    \langle \ca_{\xi} \Por, \chi \rangle_{p} = 0
\end{align}
for all $p \in \C$ and all $\chi_p \in T_{\b} \B$ and $\xi_p \in T_{\n} \N$.
\end{theorem}
\begin{proof}
From $\pi \circ s = \textrm{id}_{\B}$ it follows that $\dd \pi \circ \dd s = \textrm{id}_{T\B}$, and hence $\dd s$ is a lift of tangent vectors on $\B$.
It remains to verify that this lift is horizontal.
The variational characterization (\ref{eq:hat_n}) implies the vanishing
\begin{align} \label{eq:dL_eta_vanish}
    \dd_{\n} L(\b,\bar{\n}(\b)) = 0
\end{align}
along $\C$.
Fix an arbitrary $p = s(\b) \in \C$, and let $\xi \in \Gamma(\V)$ be any nuisance vector field.
The condition (\ref{eq:dL_eta_vanish}) implies that $\langle \dd L, \xi \rangle = 0$ along $\C$, and hence for any target vector field $\chi$, the directional derivative $\dd s(\chi) \langle \dd L, \xi \rangle $ vanishes.
Using the connection, the Leibniz rule gives
\begin{align}
    0 = \dd s(\chi) \langle \dd L, \xi \rangle = \langle \ca_{\dd s(\chi)} \dd L, \xi \rangle + \langle \dd L, \ca_{\dd s(\chi)} \xi \rangle.
\end{align}
Because the connection preserves the vertical bundle\footnote{
\label{foot:vertical_bundle}
Since the projection $\pi$ is a linear map for the flat connection, $\ca \dd \pi =0$ holds.
For any nuisance vector field $\xi$, we have $\dd \pi (\xi) =0$, and hence for any $X \in \XX(\PO)$
\begin{align}
    0 = \ca_X (\dd \pi (\xi)) = (\ca_X \dd \pi)(\xi) + \dd \pi ( \ca_X \xi) = \dd \pi ( \ca_X \xi),
\end{align}
which implies that $\ca_X \xi \in \ker[\dd \pi]$ and thus vertical.
}, the second term vanishes, and using the symmetry of the tensor $\ca \dd L$ in the affine coordinates $(\b,\n)$, we obtain $\langle \ca_{\xi} \dd L, \dd s(\chi) \rangle = 0$, showing that $s$ is horizontal.\\

\noindent In order to prove covariant Neyman orthogonality it suffices to see the vanishing of $\langle \dd L, (\ca_{\xi} \h) (\chi) \rangle$ along $\C$ according to (\ref{eq:Neyman_test}).
Since the expression is tensorial in $\xi$ and $\chi$, without loss of generality, we choose, at any $p \in \C$, a nuisance-independent vector field $\chi = \sum_i \chi^i(\b) \frac{\partial}{\partial \b^i}$ extending $\chi_p$ locally.
Then, the Leibniz rule $(\ca_{\xi} \h) (\chi) = \ca_{\xi} (\h (\chi)) - \h (\ca_{\xi} \chi)$ shows that $(\ca_{\xi} \h) (\chi)$ only has nuisance components as $\ca_{\xi} \chi$ vanishes and $\ca_{\xi}$ kills all the target components of $\h (\chi)$ ($\h$ is a horizontal lift and the target components are given by $\chi$).
The vanishing condition (\ref{eq:dL_eta_vanish}) then implies $\langle \dd L, (\ca_{\xi} \h) (\chi) \rangle = 0$ along the curve $\C$.
\end{proof}
\begin{remark}
    The second part of the proof shows that the vanishing condition for the score function $\dd L = 0$ can be replaced by the weaker condition $\dd_{\n} L = 0$ to obtain Neyman orthogonality.
\end{remark}
In this subsection, we have presented a geometrization of the construction of Neyman orthogonal scores induced from likelihood functions.
The central role of target and nuisance orthogonality with respect to the Hessian metric $\ca \dd L$ suggests a link to partially dual coordinate systems from information geometry, which we now make precise.

\subsubsection{Orthogonalization via mixed coordinate systems} \label{sec:mixed_ccordinate system}

Formally, $\dd_{\n} L(\b,\n)$ is a section of the nuisance cotangent bundle.
The affine structure induced by the flat connection $\ca$ in the $(\b,\n)$ coordinates provides a canonical local trivialization of the cotangent fibers, so that the components of $\dd_{\n} L(\b,\n)$ may be regarded as scalar functions.
Under suitable smoothness and strict-convexity assumptions on $L$, the map
\begin{align} \label{eq:coordinate_change}
    (\b,\n) \mapsto (\b,\z), \quad \z := \dd_{\n} L(\b,\n)
\end{align}
is a diffeomorphism and $(\b,\z)$ becomes a coordinate chart for $\PO$.
We denote the image of $\B \times \N$ under this map by $\B \times \NN$.
This is called a mixed coordinate system in information geometry \cite{amari2000methods,amari2016information}.\\

In this section, we show that in the mixed coordinate system, the orthogonal score is just the $\b$-component of $\dd L$, that the horizontal lift is the canonical lift of the target tangent space, and that the profile curve is the $\z = 0$ leaf.
This natural compatibility is the reason why the mixed coordinate chart is the basis for the globalization of Neyman orthogonalization beyond the infinitesimal setting in Section \ref{sec:globalization}.\\

The geometry in this section only uses standard information geometric constructions \cite{amari2000methods,amari2016information}.
We nevertheless include some basic and well-known calculations in order to establish the link to the geometry of the previous section.
We denote the coordinate change (\ref{eq:coordinate_change}) by
\begin{align}
    \phi: \B \times \N \longrightarrow \B \times \NN.
\end{align}
Its Jacobian $\dd \phi$ is given by
\begin{align}
\setlength{\arraycolsep}{6pt}
\renewcommand{\arraystretch}{1.5}
    \dd \phi = \frac{\partial (\b,\z)}{\partial (\b,\n)} =
    \begin{pmatrix}
        \frac{\partial \b_{\z}}{\partial \b_{\n}} & \frac{\partial \b_{\z}}{\partial \n} \\
         \frac{\partial \z}{\partial \b_{\n}} & \frac{\partial \z}{\partial \n}
    \end{pmatrix}
    =
    \begin{pmatrix}
        I & 0 \\
        \glet & \glee
    \end{pmatrix},
\end{align}
where we use the subscripts in $\b_{\n}$ and $\b_{\z}$ to denote the coordinate which is being held fixed.
The inverse of this lower triangular block matrix is given by
\begin{align} \label{eq:Jacobian_dpi}
\setlength{\arraycolsep}{6pt}
\renewcommand{\arraystretch}{1.5}
    \dd \phi^{-1} = \frac{\partial (\b,\n)}{\partial (\b,\z)} =
    \begin{pmatrix}
        \frac{\partial \b_{\n}}{\partial \b_{\z}} & \frac{\partial \b_{\n}}{\partial \z} \\
         \frac{\partial \n}{\partial \b_{\z}} & \frac{\partial \n}{\partial \z}
    \end{pmatrix}
    =
    \begin{pmatrix}
        I & 0 \\
        - \gleen \glet & \gleen
    \end{pmatrix},
\end{align}
where we use $\gltt,  \glee,  \glet,  \glte$ for the respective blocks of the Hessian matrix, which is consistent with the operator notation (\ref{eq:glte})-(\ref{eq:gltt}) via identification of the cotangent spaces over all $p \in \PO$ discussed above.

\begin{figure}[!ht]
\centering
\includegraphics[width=0.9\textwidth]{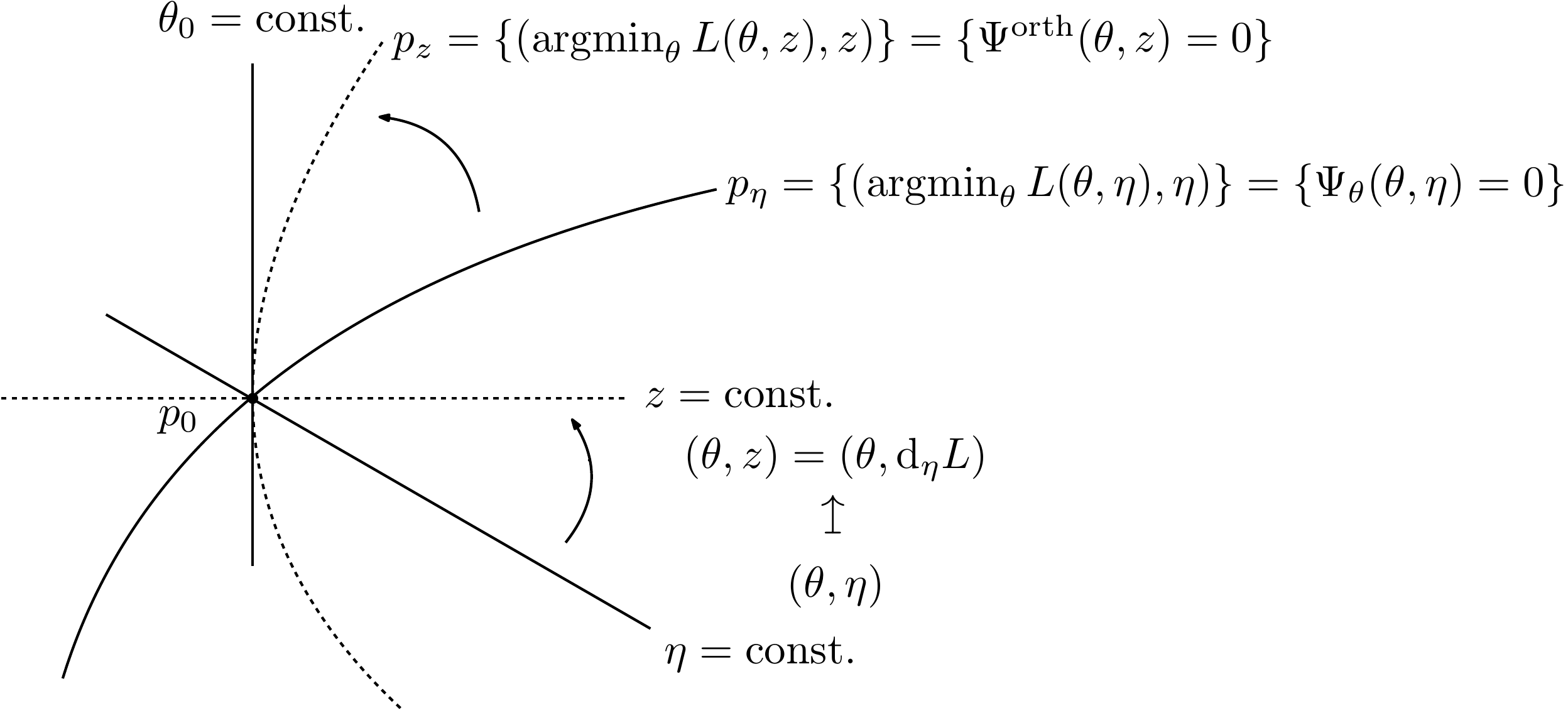}
\caption{{\bf Orthogonalized score in the mixed coordinate system.}
The naive estimation is based on the curve $p_{\n}$ which finds the target parameter by minimizing $L(\b,\n)$ for a given nuisance parameter $\n$.
The change of the coordinate system to mixed coordinates gives the estimator curve $p_{\z}$ which minimizes $L(\b,\z)$ for a fixed dual nuisance parameter $\z$.
This is equivalent to estimation via the vanishing of the orthogonalized score.
Neyman orthogonality is the property o the curve $p_{\z}$ to be tangent to the space $\b_0 = \textrm{const.}$ at the truth $\po$, i.e., the nuisance estimation error enters to second order at most.
}\label{fig2}
\end{figure}

\paragraph{The Neyman orthogonalized score}
The use of the mixed coordinate system allows a canonical formulation for estimation based on the Neyman orthogonalized score.
This is illustrated in Figure \ref{fig2}.

\noindent More explicitly, the adjoint $[\dd \phi^{-1}]^*: T^*_{(\b,\n)} \B \times \N \longrightarrow T^*_{(\b,\z)} \B \times \NN$ acts on the coordinates of covectors $\o \in T^*_p \PO$ as
\begin{align}
\setlength{\arraycolsep}{8pt}
    \begin{pmatrix}
        \o_{\b}(\b,\z) \\ \o_{\z}(\b,\z)
    \end{pmatrix} =
    [\dd \phi^{-1}]^*
    \begin{pmatrix}
        \o_{\b}(\b,\n) \\ \o_{\n}(\b,\n)
    \end{pmatrix} =
    \begin{pmatrix}
        I & -  \glte \gleen \\
        0 & \gleen
    \end{pmatrix}
    \begin{pmatrix}
        \o_{\b}(\b,\n) \\ \o_{\n}(\b,\n)
    \end{pmatrix}.
\end{align}
Applying this to $\dd L$, we obtain
\begin{align}
\setlength{\arraycolsep}{8pt}
    \dd L = \begin{pmatrix}
        \dd_{\b} L(\b,\z) \\
        \dd_{\z} L(\b,\z)
    \end{pmatrix} = \begin{pmatrix}
        \dd_{\b} L(\b,\n) - \glte \gleen \dd_{\n} L(\b,\n) \\
        \gleen \dd_{\n} L(\b,\n)
    \end{pmatrix}.
\end{align}
Comparing this expression with (\ref{eq:P_orth}), the orthogonalized score is simply the target component of the likelihood-induced score in the mixed coordinate system:
\begin{align} \label{eq:score_mixed}
     \Por = \dd_{\b} L(\b,\z).
\end{align}
This is a consequence of the fact that the horizontal lift is the canonical tangent lift in the mixed coordinate system, and hence the operator $\h^*$ is the canonical projection to of a differential 1-form to its target components, as we now discuss.

\paragraph{The horizontal lift}
The canonical bases of the tangent spaces transform, according to (\ref{eq:Jacobian_dpi}), as
\begin{align}
\label{eq:theta_transform}
\frac{\partial}{\partial \b_{\z}}&= \frac{\partial \b_{\n}}{\partial \b_{\z}} \frac{\partial}{\partial \b_{\n}}  + \frac{\partial \n}{\partial \b_{\z}}  \frac{\partial}{\partial \n} = \frac{\partial}{\partial \b_{\n}} - \gleen \glet \frac{\partial}{\partial \n}, \\
\label{eq:eta_transform}
 \frac{\partial}{\partial \z} &= \frac{\partial \b_{\n}}{\partial \z} \frac{\partial}{\partial \b_{\z}}  + \frac{\partial \n}{\partial \z}  \frac{\partial}{\partial \n} = \gleen  \frac{\partial}{\partial \n}.
\end{align}
Recall that the vertical bundle $\V$, cf. (\ref{eq:vertical_bundle}), is spanned by the nuisance tangent vectors.
According to (\ref{eq:eta_transform}), the tangent vectors $\frac{\partial}{\partial \z}$ span the same space, and hence
\begin{align}
    \V_p = \textrm{span} \left\{ \frac{\partial }{\partial \z} \right\}.
\end{align}
Moreover, comparing the expression (\ref{eq:theta_transform}) with (\ref{eq:horizontal_lift}), we have verified the following Lemma:
\begin{lemma}
The horizontal lift $\h$ is the canonical lift of $T \B$ in $(\b,\z)$ coordinates, i.e.,
\begin{align}
    \frac{\partial}{\partial \b_{\z}} = \h_p \left( \frac{\partial}{\partial \b} \right).
\end{align}
\end{lemma}
\noindent Even without comparing the explicit expressions, one finds that the span of the $\frac{\partial }{\partial \b_{\z}}$ is orthogonal to $\V_p $ by computing the representation of $\gl$ in the mixed coordinate system\footnote{
The pullback is given by
\begin{align}
    \gl_{\b,\z} = [\phi^{-1}]^* \gl_{\b,\n} = [\dd \phi^{-1}]^* \gl_{\b,\n} [\dd \phi^{-1}] =
    \setlength{\arraycolsep}{6pt}
    \begin{pmatrix}
        \gltt - \glte \gleen \glet & 0 \\
         0 & \gleen
    \end{pmatrix},
\end{align}
where we recognize $\gltt - \glte \gleen \glet$ as the Schur complement.
Equivalently, this expression could be derived based on (\ref{eq:gl_explicit}).
Also note that the Schur complement is more naturally represented by $\gl(\h(\cdot),\h(\cdot))$.
}.
Hence, by uniqueness of the horizontal bundle, we obtain
\begin{align} \label{eq:H_eta}
    \HH_p = \textrm{span} \left\{ \frac{\partial }{\partial \b_{\z}} \right\}.
\end{align}
\begin{figure}[!t]
\centering
\includegraphics[width=0.9\textwidth]{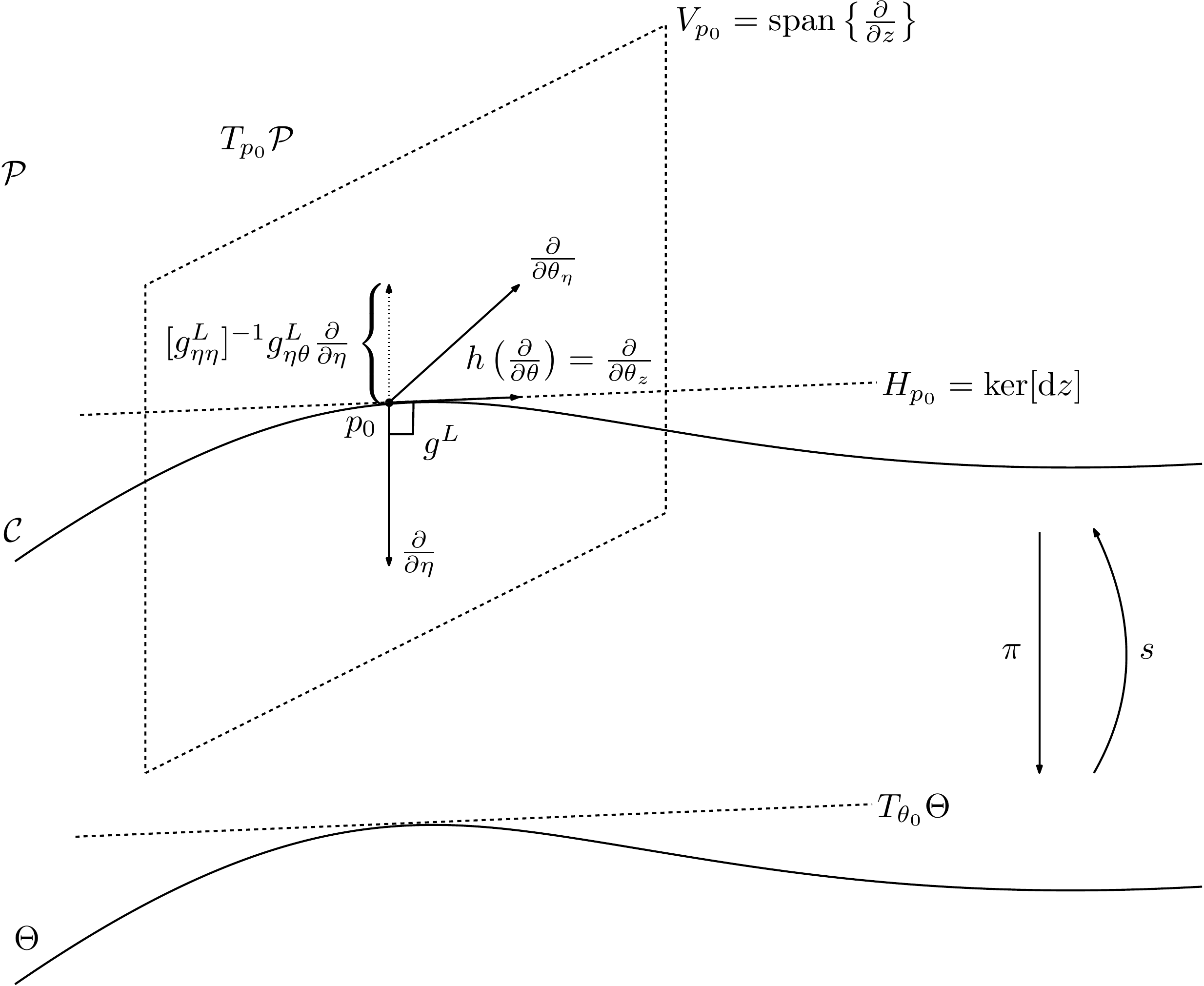}
\caption{{\bf Canonical orthogonalization via the mixed coordinate system.}
In the mixed coordinate system $(\b,\z)$, the orthogonalization and the horizontal lift become canonical:
The tangent directions of the target $\frac{\partial }{\partial \b_{\z}}$ with fixed $\z$ are exactly the tangent directions of the horizontal lift, and the correction term $\gleen \glet \frac{\partial}{\partial \n}$ which appears in the classical formula for Neyman orthogonalized scores is the $\gl$-orthogonal projection of the target tangent vectors $\frac{\partial }{\partial \b_{\n}}$ to the vertical space.
The orthogonality between horizontal and vertical spaces is the canonical duality between $\V_p = \textrm{span} \left\{ \frac{\partial }{\partial \z} \right\}$ and $\HH_p = \ker [\dd \z]$.
The profile curve $\C$ is just the horizontal lift of the target space $\B$ to $\B \times \{\z = 0\}$.
}\label{fig1}
\end{figure}
\paragraph{Dual foliations and the profile curve}
The canonical pairing between tangent and cotangent vectors in the mixed coordinate system, together with (\ref{eq:H_eta}) implies that
\begin{align} \label{eq:H_eta_2}
    \HH_p = \ker [\dd \z],
\end{align}
which means that the coordinate $\z$ is constant along horizontal lifts, and therefore $\NN$ is a base for the foliation of the probability manifold $\PO$ by horizontal leaves.
Hence, the product decomposition
\begin{align}
    \PO \simeq \B \times \NN
\end{align}
respects the orthogonal structure with respect to the metric $\gl$.
In particular, using the characterization (\ref{eq:dL_eta_vanish}) of the profile curve gives the following Lemma.
\begin{lemma} \label{lemma:profile}
    The profile curve $\C$ is the $\z = 0$ fiber of the foliation of $\PO$ by horizontal spaces.
\end{lemma}
\noindent Analogously, we have $\V_p = \ker [\dd \b_{\z}]$, which recovers $\B$ as the base of the foliation of the space by vertical fibers used in Section \ref{sec:orth_via_h}.
This is nothing but the dual affine structure underlying information geometry, and it forms the basis for the globalization in Section \ref{sec:globalization}.
The geometry presented in this subsection is sketched in Figure \ref{fig1}.

\subsection{Orthogonal scores induced by moment conditions} \label{sec:m_induced_scores}

The generalized method of moments (GMM) provides a flexible framework for statistical estimation based on moment conditions which can be thought of as a generalization of likelihood-induced scores.
Since empirical moment conditions generally cannot be satisfied simultaneously, particularly in overidentified models, estimation is typically performed by minimizing a quadratic criterion $Q$ which measures the weighted discrepancy of the empirical moments from zero.
After introducing the moment conditions via a moment bundle equipped with symmetric and positive definite tensor $\Om$, we present in Section \ref{sec:M_local} the geometry on the probability manifold induced by the pullback of $\Om$.
This is the geometry of moment-sensitivity, and we show how applying the adjoint of the horizontal lift to moment conditions yields the Neyman orthogonal score at the truth.
In Section \ref{sec:Q_local} we discuss the geometry induced by using the quadratic criterion as the $L$-function from Section \ref{sec:l_induced_scores} and constructing the resulting orthogonalization.
At the truth, the constructed scores for both geometries coincide in the case of constant $\Om$ and in general to first order, i.e., they both obey Neyman orthogonality.
We end the section by briefly comparing the two geometries away from the truth.\\

The moment bundle $\M$ is the trivial bundle
\begin{align} \label{eq:M}
    \M := \PP \times \Z^*,
\end{align}
where $\Z = \R^{\dimm}$ with $\dimm \geq \dimb + \dimn$, and $\Z^*$ denotes its linear dual.
A moment condition $\m$ is a $\W$-family of global sections
\begin{align}
    \m: \W \longrightarrow \Gamma(\M),
\end{align}
which give the expected moment condition
\begin{align}
M(p) = \E{W \sim \po} [\m(W;p)]
\end{align}
as a section $M \in \Gamma(\M)$.
It is required to satisfy $M(\po)=0$ at the truth.
Note that this is a generalization of the score function $\dd L$, where the moment bundle $\M$ becomes the cotangent bundle $T^*\PO$.
In analogy to a metric tensor which is a linear isomorphism between tangent and cotangent spaces, we define a tensor $\Om$ on $\M$ as a smooth family of maps
\begin{align}
    \Om_p: \Z_p \longrightarrow \Z^*_p
\end{align}
over $\PO$ such that $\Om_p$ induces a symmetric and positive definite bilinear form on $\Z_p$\footnote{
In semiparametric inference, the standard choice is the moment covariance matrix
\begin{align}
    \Om_p = \E{W \sim \po} \left[ m(W;\po) m(W;\po)^\t \right].
\end{align}
This choice yields an asymptotically efficient estimator, minimizing the asymptotic covariance matrix in the positive-semidefinite ordering among GMM estimators based on the same moment conditions \cite{Newey1994}.
}.
Since $\M$ has a canonical trivialization, we identify $M$ with a $\Z^*$-valued map, and denote by $\dd M$ the differential
\begin{align}
    \dd M_p: T_p \PO \longrightarrow \Z_p^*
\end{align}
and the canonical flat connection on $\M$, denoted by $\cm$, then satisfies
\begin{align}
    \cm_{\xi} M = \dd M(\xi), \quad \xi \in \XX(\PO).
\end{align}

\subsubsection{Orthogonalization via the moment-sensitivity metric} \label{sec:M_local}

The pullback of $\Omi$ induces metric tensor $\gm \in \OO(\PO) \otimes \OO(\PO)$ on $\PO$ as
\begin{align}
    \gm = M^*\Omi = [\dd M]^* \Omi\dd M = \langle \dd M, \Omi \dd M\rangle,
\end{align}
which serves as the analogue of $\gl$.
This tensor is symmetric, and assuming that $\dd M$ has full rank, it is positive definite and thus a Riemannian metric tensor.
The differential splits as $\dd M = (\dd_{\b} M, \dd_{\n} M)$ through the restrictions
\begin{align}
    &\dd_{\b} M_p:= \left. \dd M_p \right|_{T_p\B}: T_p\B \longrightarrow \Z_p^* \\
    &\dd_{\n} M_p:= \left. \dd M_p \right|_{T_p\N}: T_p\N \longrightarrow \Z_p^*
\end{align}
and in analogy with Section \ref{sec:orth_via_h} we obtain the block decomposition
\setlength{\arraycolsep}{5pt}
\renewcommand{\arraystretch}{1.2}
\begin{align}
    \gm =     \begin{pmatrix}
        \gmtt & \gmte \\
        \gmet & \gmee
    \end{pmatrix} :=
    \begin{pmatrix}
        [\dd_{\b} M]^* \Omi\dd_{\b} M & [\dd_{\b} M]^* \Omi\dd_{\n} M\\
        [\dd_{\n} M]^* \Omi\dd_{\b} M & [\dd_{\n} M]^* \Omi\dd_{\n} M
    \end{pmatrix}.
\end{align}
The horizontal lift $\h_p: T_p\B \longrightarrow T_p \PO$ of $T\B$ with respect to $\gm$ is given by (\ref{eq:horizontal_lift})
\begin{align} \label{eq:horizontal_lift_M}
    \h_p(\chi_p) = \begin{pmatrix}
        \textrm{id}_{T_{\b} \B} \\
        - \gmeen \gmet
    \end{pmatrix} \chi_p,
\end{align}
and the geometry dictates its natural extension to $\Z_p$:
\begin{align}
    \th_p : T_p\B \xlongrightarrow{\h_p} T_p \PO \xlongrightarrow{\dd M = (\dd_{\b} M, \dd_{\n} M)} \Z^*_p \xlongrightarrow{\Omi} \Z_p.
\end{align}
By analogy with (\ref{eq:P_orth}), we define the orthogonal score $\Por_M$ induced by the moment condition $M$ through the action of the adjoint of $\th_p$
\begin{align}
\label{eq:M_orth}
    \Por_M := {\th_p}^*\left(M\right) &= \h_p^*
    \begin{pmatrix}
        [\dd_{\b} M]^* \Omi M \\
        [\dd_{\n} M]^* \Omi M
    \end{pmatrix}  \\
    \label{eq:M_orth_explicit}
    &= [\dd_{\b} M]^* \Omi M  - \gmte \gmeen [\dd_{\n} M]^* \Omi M,
\end{align}
where (\ref{eq:M_orth_explicit}) is obtained from the explicit expression (\ref{eq:horizontal_lift_M}) for the horizontal lift.
It is the classical formula presented in \cite{chernozhukov2018double}, Section 2.2.2. and therefore it is known to obey Neyman orthogonality at the truth.
Here, instead of an explicit calculation, we give a proof which is based on geometry and the definition $\Por_M = \th_p^*\left(M\right)$.
\begin{lemma} \label{lemma:Neyman_M}
    The score $\Por_M = \th_p^*\left(M\right)$ is Neyman orthogonal at the truth.
\end{lemma}
\begin{proof}
    The proof is analogous to the computation (\ref{eq:Neyman_test}).
    Let $\chi$ be a target vector field and $\xi$ a nuisance vector field.
    Then we have
    \begin{multline}
        \label{eq:Neyman_test_M}
        \left\langle \ca_{\xi} \Por_M, \chi \right\rangle = \left\langle \th^* \left(\ca_{\xi} M\right), \chi \right\rangle +  \left\langle  \left(\ca_{\xi} \th^*\right) M, \chi \right\rangle = \\ \left\langle [\dd M]^* \Omi \ca_{\xi} M, \h(\chi) \right\rangle + \left\langle   M, \left(\ca_{\xi} \th\right) \chi \right\rangle = \gm\left(\xi,\h(\chi)\right) + \left\langle   M, \left(\ca_{\xi} \th\right) \chi \right\rangle,
    \end{multline}
    where we have used $\ca_{\xi} M = \dd M(\xi)$.
    The first term vanishes because $\h(\chi)$ is orthogonal to nuisance vector fields, and the second term vanishes at the truth because $M$ does.
\end{proof}
\noindent Note that the classical explicit formula (\ref{eq:M_orth_explicit}) for the orthogonalized score holds even away from the truth.
\begin{remark}
Regarding the geometry on $T\PO$ and $T^*\PO$, we are led to consider the moment-induced score
\begin{align} \label{eq:mu}
    \mu := [\dd M]^* \Omi M \in \OO(\PO)
\end{align}
on the probability manifold which is being orthogonalized via the adjoint $\h^*$ of the horizontal lift as the analogue of $\dd L$.
\end{remark}
\noindent We now turn to the geometry induced by the quadratic criterion.

\subsubsection{Orthogonalization via the quadratic criterion} \label{sec:Q_local}

In semiparametric inference \cite{hansen1982large,newey1994large}, the minimization of quadratic GMM criterion
\begin{align}
    Q := \frac{1}{2} \left\langle M, \Omi M \right\rangle
\end{align}
yields the truth via global minimization
\begin{align}
    \po = \argmin_{p \in \PO} Q(p)
\end{align}
and the profile curve as
\begin{align}
    \C := \left\{ (\b,\bar{\n}(\b) \right\}, \quad \bar{\n}(\b) = \argmin_{\n \in \N_{\b}} Q(\b,\n).
\end{align}
Under suitable regularity and convexity assumptions, setting $L = Q$, the geometry developed in Section \ref{sec:l_induced_scores} can be applied to Neyman orthogonalization in the setting of GMM, with the corresponding Riemannian metric tensor $\gq = \ca \dd Q$.
We obtain
\begin{align}
    &\dd Q = \langle \dd M, \Omi M \rangle + \frac{1}{2} \left\langle M, \left( \cm \Omi \right) M \right\rangle \\
    \label{eq:gq_explicit}
    &\ca \dd Q =  \gm + \langle \ca \dd M, \Omi M \rangle +  \langle \dd M, \left( \cm \Omi \right) M \rangle  + \frac{1}{2} \ca \left\langle M, \left( \cm \Omi \right) M \right\rangle.
\end{align}
In applications, the tensor $\Om$ is independent of $p$, i.e., $\cm \Om = 0$, which gives the simplified expression
\begin{align} \label{eq:gq_vs_gm_1}
    &\dd Q = \langle \dd M, \Omi M \rangle = [\dd M]^* \Omi M  \\
    \label{eq:gq_vs_gm_2}
    &\gq =  \gm + \langle \ca \dd M, \Omi M \rangle.
\end{align}
Moreover, at the truth, the moment conditions vanish, which leads to
\begin{align} \label{eq:gq_vs_gm_po}
    \gq_{\po} =  \gm_{\po}
\end{align}
Equation (\ref{eq:P_orth}) gives the orthogonalized score as
\begin{align}
   \Por_Q &= \h^*(\dd Q) = \dd_{\b} Q - \gqte  \gqeen \dd_{\n} Q.
\end{align}
If $\cm \Om = 0$, holds, then (\ref{eq:gq_vs_gm_1})-(\ref{eq:gq_vs_gm_po}) imply that the scores $\Por_Q$ and $\Por_M$ coincide to first order at the truth.
In particular, Theorem \ref{thm:Neyman_L} yields the following corollary.
\begin{corr}
    The score $\Por_Q$ obeys covariant Neyman orthogonality at the truth and on the profile curve $\C$ whenever $\gq$ is positive definite.
\end{corr}
\noindent Note that the existence of a neighborhood of $\po$ where $\gq$ is positive definite follows from the positive definiteness of $\gm$ and (\ref{eq:gq_vs_gm_po}), together with continuity of (\ref{eq:gq_vs_gm_2}).
\begin{remark}
    Note that the expression (\ref{eq:gq_explicit}) for the Hessian metric $\gq$ is a refinement over $\gl$ from Section \ref{sec:l_induced_scores} as it additionally accounts for the covariant dependence of the tensor $\Om$.
    This provides additional structure into the geometry of semiparametric inference.
    For example, in Section \ref{sec:global_m}, this dependence is used to achieve exact global Neyman orthogonality of the score $\Por_Q$.
\end{remark}

\paragraph{Comparison of $\gm$- and $\gq$-induced geometries}

First, we note that the $\gm$-induced geometry gives the classical formula (\ref{eq:M_orth_explicit}) for the orthogonalized score, even in the case of varying $\Om$, i.e., $\cm \Om \neq 0$.
Note that although $\cm \Om = 0$ is a common GMM assumption \cite{hansen1982large,newey1994large}, varying $\Om$ is used in methods like continuously updated GMM \cite{HansenHeatonYaron1996}.
Moreover, the metric $\gm$ is obtained naturally by pullback of $\Om$ and captures the sensitivity of the moment conditions \cite{tanaka2025efficiency}.
Finally, whenever $\dd M$ has full rank, $\gm$ is positive definite and hence determines a Riemannian structure on the probability manifold whereas $\gq$ can become singular or indefinite \cite{NocedalWright2006,ForneronZhong2023}.
Hence, the $\gm$-induced setup seems mathematically more natural than the $\gq$-induced one at first glance.
However, the $L$-induced geometry behaves cleanly because the Hessian is given by the covariant derivative of the score, which is by construction satisfied for $L=Q$ (the score being $\dd Q$) but not for the $\gm$-induced geometry, as
\begin{align} \label{eq:mu_vs_mg}
    \ca \mu = \gm + \langle \ca \dd M, \Omi M \rangle +  \langle \dd M, \left( \cm \Omi \right) M \rangle
\end{align}
with the score $\mu := [\dd M]^* \Omi M$, cf. (\ref{eq:mu}).
\begin{example} \label{example:M}
The equality between $\ca \mu$ and $\gm$ can be forced when $\mu$ is integrable, i.e, if there exists a smooth and $\ca$-strongly convex potential $\Po: \PO \longrightarrow \R$ such that
\begin{align}
    \mu = \dd \Po.
\end{align}
Then $M = \mu$ and $\Om = \ca \dd \Po$ lead to
\begin{align}
    \gm = [\dd M]^* \Omi \dd M = \Om \Omi \Om = \Om = \ca \mu.
\end{align}
This is essentially the setup of the $L=\Po$-induced geometry, and the estimation (before orthogonalization) is performed by minimizing the negative likelihood function $\Po$.
Note that the quadratic criterion in this case is
\begin{align}
    Q = \frac{1}{2} \langle M, \Omi M \rangle = \frac{1}{2} \langle \dd \Po, \left[\ca \dd \Po\right]^{-1} \dd \Po \rangle,
\end{align}
which is not $\Po$ in general, and the two geometries differ.
\end{example}
The geometry induced by $Q$ is statistically motivated.
In particular, when the empirical moment scores cannot be solved, the minimization of $Q$ provides a viable target.
Moreover, whenever $\gq$ is positive definite, the incompatibility between the score and the Hessian metric tensor discussed above does not occur and one gets a nicely behaved Hessian geometry.
We discuss this in the next section, where we analyze the global properties of the $L$ (and thus $\gq$)-induced geometry.
It turns out that the incompatibility (\ref{eq:mu_vs_mg}) poses severe restrictions on producing analogous global results for the $\gm$-induced geometry albeit the seemingly clean local theory - we revisit this matter in the end of the next section.\\

In this section, we have reformulated the Neyman orthogonalization of score-based estimation and GMM in differential geometric language.
The central conceptual result is that the orthogonalization is not a change of the score itself but a change from the factorization $\B \times \N$ of the probability manifold where the target leaves are given by $\B \times \{\n\}$ to a representation in which the target leaves are horizontal.
In the case of $L$-induced geometry, we also presented a suitable mixed coordinate system for this foliation where the target and nuisance directions are mutually orthogonal and the horizontal leaves are given by $\B \times \{\z\}$.
In the following section, we discuss how the infinitesimal theory at the truth can be extended away from it through the dually flat affine structure of the probability manifold \cite{amari2000methods} based on the mixed coordinate system.

\section{The geometry of finite displacements} \label{sec:globalization}

In this section, we globalize the theory from Section \ref{sec:infinitesimal} by replacing infinitesimal quantities at the truth $\po$ based on the target and nuisance directions $\xi_{\po}$ and $\chi_{\po}$ with finite differences originating from geodesic transport in these direction, which we make precise in Section \ref{sec:L_global_prelim}.
Thereby, the mixed coordinate system introduced in Section \ref{sec:mixed_ccordinate system} allows for a clean decoupling of nuisance errors and target displacement effects.
After the setup in Section \ref{sec:sub_finite_L}, we introduce the Lemma \ref{lemma:Por_evolution} on the transport of the orthogonal score as the main tool for the quantification of the decoupling.
In particular, it establishes how the Amari-Chentsov tensor controls the vertical errors while the Schur complement controls the horizontal target displacements.
Based on this, we treat higher-order orthogonalization in Section \ref{sec:higher_order_orth}, finite response theory in Section \ref{sec:fin_response}, global exact orthogonality in Section \ref{sec:global_Neyman} and moment-induced geometry in Section \ref{sec:global_m}.
Although the moment-induced geometry admits an analogue of Lemma \ref{lemma:Por_evolution}, it does not allow for a clean decoupling of target and nuisance displacements due to the lack of a dual nuisance coordinate.
Hence, the dually flat structure in the probability manifold is particularly well-suited for orthogonalization and debiasing techniques.

\subsection{Geometric preliminaries} \label{sec:L_global_prelim}

\begin{figure}[!t]
\centering
\includegraphics[width=0.9\textwidth]{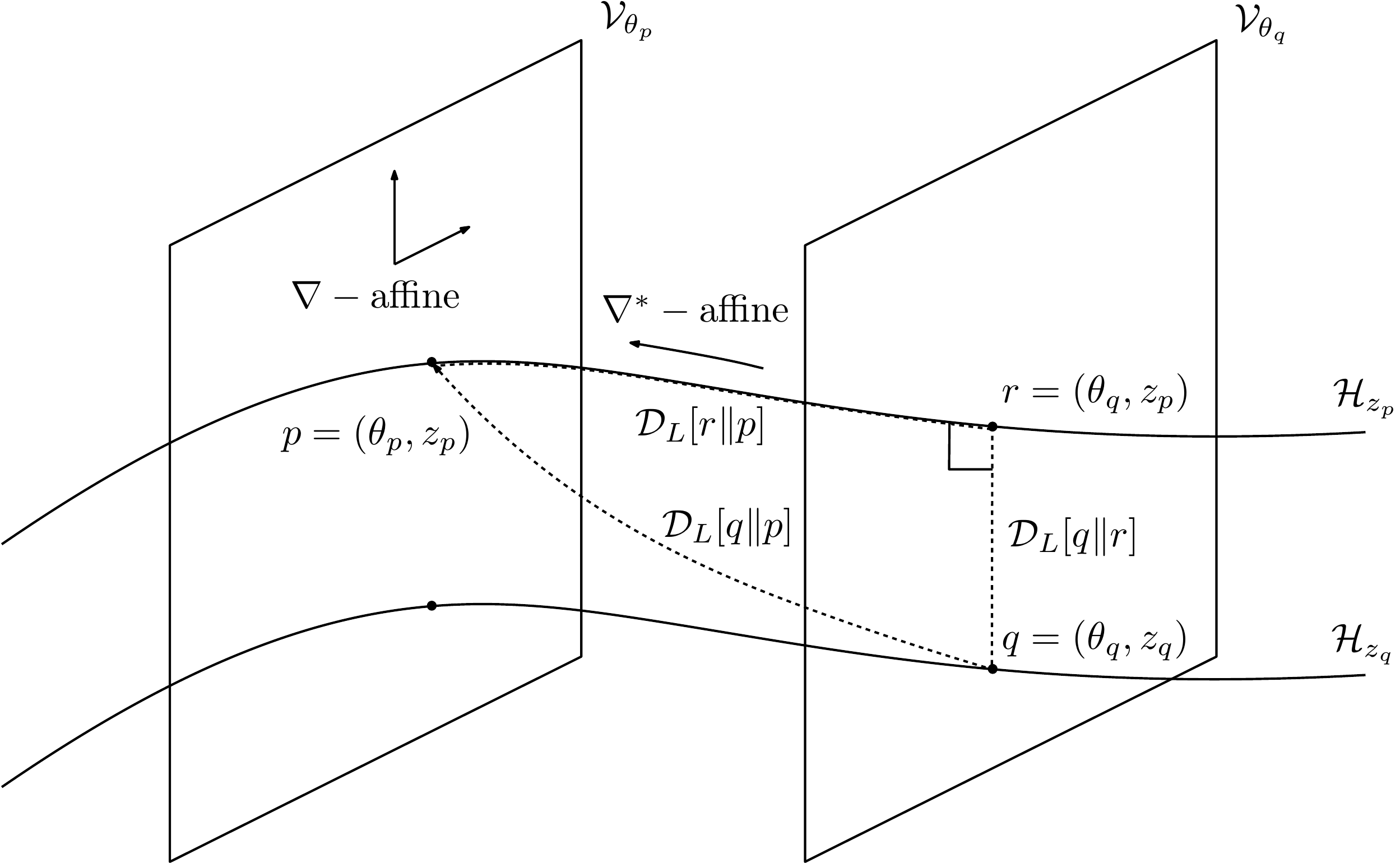}
\caption{{\bf Finite displacement geometry.}
The local geometry from Figure \ref{fig1} is extended by identifying the horizontal spaces $\HH_p$ with the leaves $\HHH_{\z}$ and the vertical spaces $\V_p$ with the leaves $\VV_{\b}$, thereby identifying tangent vectors with points on the probability manifold and allowing for the analysis of the geometry of finite displacements and target estimation and nuisance errors.
The vertical leaves are $\ca$-affine and horizontal leaves are $\ca^*$-affine (the figure is drawn in $\ca$-affine coordinates).
At an intersection point $r = \HHH_{\z_p} \cap \VV_{\b_q}$ between horizontal and vertical leaves containing $p = (\b_p,\z_p)$ and $q=(\b_q,\z_q)$, the generalized Pythagorean relation $\DL[q\|p] = \DL[q\|r] + \DL[r\|p]$ holds true.
}
\label{fig3}
\end{figure}

We endow the mixed $(\b,\z)$-coordinate system from the previous section with more details and background.
This subsection can be skipped by readers who are familiar with information geometry, for whom a brief look at Figure \ref{fig3} might suffice.
For the reader who is not accustomed to information geometry, we concisely present the central objects we will need in this section, and sketch derivations in the footnotes to provide a certain level of self-containment.\\

As a preliminary for the globalization, we need a notion of parallel transport which is compatible with the mixed coordinates because transporting a nuisance tangent vector $\xi_p \in \V_{p}$ and a horizontal target tangent vector $\chi_p \in \HH_{p}$ with the affine connection $\ca$ does not generally preserve their metric pairing as $\ca \gl \neq 0$.
Therefore, we equip the probability manifold $\PO$ with the dual connection $\ca^*$ such that
\begin{align} \label{eq:dual_connection}
    X \gl (Y,Z) = \gl(\ca_X Y, Z) + \gl(Y, \ca^*_X Z), \quad X,Y,Z \in \XX(\PO)
\end{align}
Given $\gl$ and $\ca$, this defines $\ca^*$ uniquely.
The flatness of $\ca$ implies the flatness of $\ca^*$, and the Hessian structure of $\gl$ implies torsion-freeness of the dual connection.
The dually flat structure $(\PO,\gl,\ca,\ca^*)$ on a probability manifold is a standard construction in information geometry \cite{amari2000methods,amari2016information} and in Hessian geometry \cite{shima2007geometry} as it makes parallel transport compatible with the metric pairing\footnote{
Given a smooth curve $\gamma: [0,1] \longrightarrow \PO$ and two initial tangent vectors $\xi(0) \in \V_{\gamma(0)}$ and $\chi(0) \in \HH_{\gamma(0)}$ and their parallel transport $\ca_{\dot{\gamma}(t)} \xi(t) = 0$ and $\ca^*_{\dot{\gamma}(t)} \chi(t) = 0$ along $\gamma$, one obtains
\begin{align}
    \frac{\dd}{\dd t} \gl(\xi(t),\chi(t)) = \gl( \ca_{\dot{\gamma}(t)} \xi(t),\chi(t)) + \gl(\xi(t), \ca^*_{\dot{\gamma}(t)} \chi(t)) = 0,
\end{align}
and therefore, since $\xi(0)$ and $\chi(0)$ are orthogonal, the dual parallel transport preserves orthogonality, i.e., $\gl(\xi(t),\chi(t)) = 0$ for all $t \in [0,1]$.
}.\\

Let $p,q \in \PO$ and let $v \in T_p \PO$ such that the $\ca$-geodesic $\gamma :[0,1] \longrightarrow \PO$ from $p$ to $q$ is given by $\gamma(t) = \textrm{Exp}^{\ca}_p (t v), t \in [0,1]$\footnote{
In the affine coordinates for $\ca$, the geodesic $\gamma :[0,1] \longrightarrow \PO$ between two points $p=(\b_p,\n_p)$ and $q = (\b_q,\n_q)$ is given by the affine interpolation $\gamma (t) = (1-t)(\b_p,\n_p) + t (\b_q,\n_q)$.
}.
The $L$-induced Bregman divergence $\DL: \PO \times \PO \longrightarrow \R_{\geq 0}$ is defined as the $(1-t)$-weighted energy of the geodesic \cite{ay2015novel}, i.e.,
\begin{align} \label{eq:DL_int}
    \DL[ q\| p] := \int_0^1 (1-t) \gl_{\gamma(t)} \left(\dot{\gamma},\dot{\gamma} \right) \dd t.
\end{align}
Note that $\DL[ q\| p] = 0$ if and only if $p =q$ and that the Bregman divergence is asymmetrical, i.e., $\DL[ q\| p] \neq \DL[p\| q]$ in general.
This representation (\ref{eq:DL_int}) shows that, although $\DL$ is usually called a pseudo-distance, it rather behaves like a squared (pseudo-)distance.
Since $\gl = \ca \dd L$, the above formula can be integrated to
\begin{align} \label{eq:DL_exp}
    \DL[ q\| p] = L(q) - L(p) - \langle \dd L, v \rangle_p,
\end{align}
The analogous formulae hold in the $\ca^*$-affine coordinates $(\y,\z) = (\dd_{\b} L, \dd_{\n} L)$, however with the reversed direction of the geodesic $\gamma^*(t) = \textrm{Exp}^{\ca^*}_q (t w), t \in [0,1], w \in T_q \PO$ (note that this is not just reversal of the direction of $\gamma(t)$ but a different path).
We have the corresponding integral formula $ \DL[ q\| p] := \int_0^1 (1-t) \gl_{\gamma^*(t)} \left(\dot{\gamma}^*,\dot{\gamma}^* \right) \dd t$ and a formula analogous to (\ref{eq:DL_exp}) where $L$ is replaced by its Legendre dual \cite{amari2000methods,ay2015novel}.
From (\ref{eq:DL_int}), the local expansion is computed\footnote{
Using the integral representation $\DL\left[ \left.\textrm{Exp}^{\ca}_p (t v) \right\| p\right]  = \int_0^t (t-s) \gl_{\gamma(s)} \left(\dot{\gamma}(s),\dot{\gamma}(s) \right) \dd s$, we compute
\begin{align}
    \frac{\dd}{\dd t} ~&\DL\left[ \left.\textrm{Exp}^{\ca}_p (t v) \right\| p\right] = \int_0^t \gl_{\gamma(s)} \left(\dot{\gamma}(s),\dot{\gamma}(s) \right) \dd s, \\
    \frac{\dd^2}{\dd t^2} &\DL\left[ \left.\textrm{Exp}^{\ca}_p (t v) \right\| p\right] =  \gl_{\gamma(t)} \left(\dot{\gamma}(t),\dot{\gamma}(t) \right), \\
    \frac{\dd^3}{\dd t^3} &\DL\left[ \left.\textrm{Exp}^{\ca}_p (t v) \right\| p\right] = \frac{\dd}{\dd t} \gl_{\gamma(t)} \left(\dot{\gamma},\dot{\gamma} \right) = ( \ca_{\dot{\gamma}} \gl ) \left(\dot{\gamma},\dot{\gamma} \right) + 2 \gl \left( \ca_{\dot{\gamma}} \dot{\gamma} , \dot{\gamma}  \right) =  ( \ca_{\dot{\gamma}} \gl ) \left(\dot{\gamma},\dot{\gamma} \right).
\end{align}
The term $2 \gl \left( \ca_{\dot{\gamma}} \dot{\gamma} , \dot{\gamma}  \right) $ vanishes because $\gamma$ is a $\ca$-geodesic, i.e., $\ca_{\dot{\gamma}} \dot{\gamma} = 0$.
} as
\begin{align} \label{eq:Bregman_expansion}
    \DL\left[ \left.\textrm{Exp}^{\ca}_p (t v) \right\| p\right] = \frac{t^2}{2} \gl_p(v,v) + \frac{t^3}{6} C_p(v,v,v) + \mathcal{O}(t^4),
\end{align}
whereby
\begin{align} \label{eq:AC_tensor}
C(X,Y,Z) := (\ca_X \gl) (Y,Z)
\end{align}
is the Amari–Chentsov tensor.
Combining the Leibniz rule $X \gl(Y,Z) = (\ca_X \gl)(Y,Z) + \gl(\ca_X Y, Z) +  \gl( Y, \ca_X Z)$ with the defining property (\ref{eq:dual_connection}) of the dual connection gives the representation $C(X,Y,Z) = \gl\left( (\ca^* -\ca)_X Y,Z \right)$.
In this sense, the Amari–Chentsov tensor encodes the asymmetry of the two dual connections \cite{ay2017information}\footnote{
In the affine coordinates $x=(\b,\n)$, the tensor is given by $C_{ijk} = \frac{\partial^3 L}{\partial x^i \partial x^j \partial x^k}$.
}.
It also controls the asymmetry of the Bregman divergence as the integral formula (\ref{eq:DL_int}) implies $\DL[ p\| q] := \int_0^1 t \gl_{\gamma(t)} \left(\dot{\gamma},\dot{\gamma} \right) \dd t$ and hence
\begin{align}
    \DL[ q\| p] - \DL[ p\| q] = \int_0^1 (1-2t)  \gl_{\gamma(t)} \left(\dot{\gamma},\dot{\gamma} \right) \dd t = - \int_0^1 t (1-t)  C_{\gamma(t)}(\dot{\gamma},\dot{\gamma},\dot{\gamma}) \dd t,
\end{align}
which follows from integration by parts.
The Amari–Chentsov tensor is known to control finite estimation errors \cite{Bach2010SelfConcordance,OstrovskiiBach2021,ChowdhuryEtAl2023Bregman}, and it will play a central role in this section.\\

The mixed coordinate system introduced in Section \ref{sec:mixed_ccordinate system} is adjusted to this dually flat structure:
The product decomposition of the probability manifold in the mixed coordinate system with the canonical projections
\begin{equation} \label{eq:P_prod}
    \begin{tikzcd}
    & \PO \simeq \B \times \NN \arrow[dl, "\pi_{\B}"'] \arrow[dr, "\pi_{\NN}"] & \\
    \B & & \NN
\end{tikzcd}
\end{equation}
gives a fibration of $\PO$ with base $\B$ and leaves $\pi_{\B}^{-1}(\b), \b \in \B$, as well as a dual fibration with base $\NN$ and leaves $\pi_{\NN}^{-1}(\z), \z \in \NN$.
We refer to the literature \cite{amari2000methods,amari2016information} for the fact that the leaves $\pi_{\B}^{-1}(\b), \b \in \B$ are $\ca$-affine spaces and the leaves $\pi_{\NN}^{-1}(\z), \z \in \NN$ are $\ca^*$-affine spaces.
Hence, for any $p = (\b,\z)$, we have the canonical identifications
\begin{align}
\label{eq:canonical_vert}
     &\VV_{\b} := \pi_{\B}^{-1}(\b) \simeq \V_p \\
\label{eq:canonical_hor}
     &\HHH_{\z} :=  \pi_{\NN}^{-1}(\z) \simeq \HH_p
\end{align}
between the nuisance leaves and vertical fibers of the tangent space as well as target leaves and the horizontal fibers (whereby $p$ on the left hand side is identified with $0$ on the right hand side).
Hence, the factorization (\ref{eq:P_prod}) provides dually orthogonal affine foliations of the probability manifold which globalize the tangent space decomposition into horizontal and vertical spaces.\\

The Bregman divergence globalizes the orthogonality between horizontal and vertical tangent spaces via the generalized Pythagorean theorem as follows \cite{amari2016information}:
For any three points $p = (\b_p,\z_p),q=(\b_q,\z_q),r \in \PO$, the Bregman divergence obeys the three-point identity
\begin{align} \label{eq:three_point}
    \DL[q\|p] = \DL[q\|r] + \DL[r\|p] + \langle \dd L - \tau^{\ca}_{p \rightarrow r} \dd L, v_{rq} \rangle_r,
\end{align}
where $\tau^{\ca}_{p \rightarrow r}$ is the $\ca$-parallel transport from $p$ to $r$ and $v_{rq} := (\textrm{Exp}^{\ca}_r)^{-1} (q) \in T_r \PO$.
Now suppose that $r$ is the intersection point $r = \HHH_{\z_p} \cap \VV_{\b_q}$ (by a slight abuse of notation because $r$ is unique) between the horizontal leaf containing $p$ and the vertical leaf containing $q$.
Then $v_{rq}$ is a vertical tangent vector.
Moreover, the parallel transport along the horizontal leaf $\tau^{\ca}_{p \rightarrow r} \dd L$ has the same $\z$-components at $r$ as $\dd L$, and hence $\langle \dd L - \tau^{\ca}_{p \rightarrow r} \dd L, \cdot \rangle_r$ annihilates the vertical tangent space.
In this case, the last term in (\ref{eq:three_point}) vanishes and the Bregman divergence $\DL[q\|p]$ satisfies the generalized Pythagorean relation
\begin{align} \label{eq:gen_Pythagoras}
    \DL[q\|p] = \DL[q\|r] + \DL[r\|p], \quad r = \HHH_{\z_p} \cap \VV_{\b_q}
\end{align}
The geometry presented in this section is summarized in Figure \ref{fig3}.
It provides all the ingredients for a natural extension of the infinitesimal theory to finite displacements through the identifications (\ref{eq:canonical_vert}) and (\ref{eq:canonical_hor}) and through the fact that the Bregman divergence globalizes the Riemannian metric via (\ref{eq:Bregman_expansion}).

\subsection{Setup} \label{sec:sub_finite_L}

\begin{figure}[H]
\centering
\includegraphics[width=0.85\textwidth]{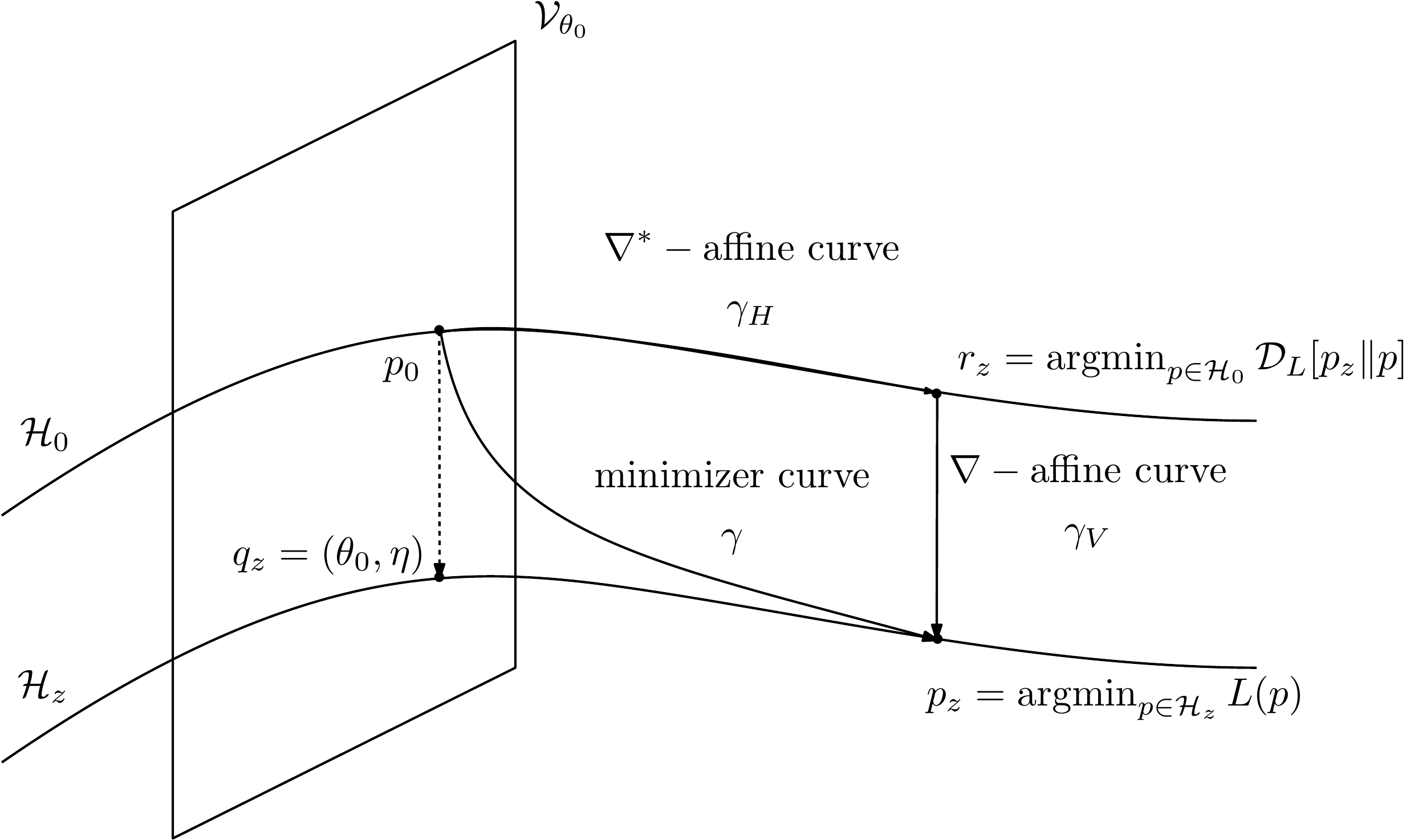}
\caption{{\bf Setup of finite displacements.}
We track how the error in nuisance estimation, given by $\n_0 - \n$, propagates to the target estimator $\pi(p_{\z})$, whereby $p_{\z}$ is obtained by minimizing $L$ along a horizontal leaf (which is equivalent to estimation via the orthogonalized score).
The generalized Pythagorean relation implies the variational characterization of the respective points.
Then, Theorem \ref{thm:displacement_1} quantifies the error when moving along the curve of minimizers between the leaves, and the dually flat structure of the probability manifold allows for a more refined analysis:
When moving the vertical leaf, the difference in the nuisance coordinate between the horizontal leaves $\HHH_0$ and $\HHH_z$ varies, whereas the difference in the dual nuisance coordinates is constant.
This allows for a clean decoupling of the effects of the estimation error attributed to the horizontal displacement caused by the vertical displacement, which is obtained by transport of the orthogonal score (Lemma \ref{lemma:Por_evolution}) along the horizontal curve $\gh$ followed by transport along the vertical curve $\gv$ (Theorem \ref{thm:displacement_2}).
}
\label{fig4}
\end{figure}

In Section \ref{sec:l_induced_scores}, we have established the following (infinitesimal) geometric understanding of Neyman orthogonality:
A nuisance displacement does not change the profile of the likelihood function $L$ along the horizontal leaf $\z = 0$, up to first order.
This does not require a modification of the function $L$ but is a consequence of the choice of the coordinate system.
In this section we analyze how the target estimator shifts when $L$ is minimized on a horizontal leaf away from the leaf through the truth.
The global geometric setup is sketched in Figure \ref{fig4}.\\

Using the canonical identification (\ref{eq:canonical_vert}) of nuisance tangent vectors at the truth $\po = (\b_0,\z=0)$ with points in the vertical leaf $\VV_{\po}$, we are led to study the displacement of the target minimizer on the horizontal leaf $\Hz$ through $\qz := (\b_0,\z)$.
Note that the displacement of the dual nuisance coordinate is in one-to-one correspondence with a displacement of the primal nuisance coordinate by $\d := \n - \n_0$, whereby $\qz := (\b_0,\n)$ in the primal coordinate system.
The dual nuisance coordinate can be obtained by integration along the $\ca$-geodesic $\gamma(t) = \textrm{Exp}^{\ca}_{\po}(t\d) = (\b_0, \n_0 + t \d)$ between $\po$ and $\qz$:
\begin{align}
    \z = \int_0^1 \frac{\partial z}{\partial \n}\frac{\dd}{\dd t}\n (t) \dd t = \int_0^1 [\glee]_{\gamma(t)} \d \dd t.
\end{align}
For any $p \in \Hz$, the generalized Pythagorean relation (\ref{eq:gen_Pythagoras}) gives
\begin{align}
    \DL[ \po \| p] = \DL[ \po \| \qz] + \DL[ \qz \| p].
\end{align}
As $\DL[ \qz \| p]$ is nonnegative, we obtain the variational characterization
\begin{align} \label{eq:var_r}
    \qz = \argmin_{p \in \Hz} \DL[ \po \| p].
\end{align}
If $\Hz$ contains a unique minimizer of $L$, which we denote as
\begin{align}
    \pz := \argmin_{p \in \Hz} L(p),
\end{align}
then this minimizer is obtained as the complementary projection to (\ref{eq:var_r}):
Using the expression (\ref{eq:DL_exp}) for the Bregman divergence between any point $p$ and the truth with the vanishing condition $\dd L(\po) = 0$ gives
\begin{align}
    \DL[ p\| \po] = L(p) - L(\po),
\end{align}
which leads to
\begin{align}
    \pz = \argmin_{p \in \Hz} \DL[ p\| \po].
\end{align}
The point $\pz$ with target coordinate $\bz = \pi_{\B}(\pz)$ has a vertical projection ${\rz:=(\bz,0)}$ onto $\HHH_0$ which is characterized by the variational principle
\begin{align}
    \rz &= \argmin_{p \in \HHH_0} \DL[ \pz \| p] \\
        &= \argmin_{p \in \VV_{\bz}} \DL[ p \| \po].
\end{align}

\subsection{Transport of the score} \label{sec:transport_of_score}

Having given the variational formulae, we now deal with the estimation error in the target parameter, i.e., we are interested in the target coordinate of the shifted minimizer $\bz = \pi_{\B}(\pz)$.
We start with a characterization of the minimizers of $L$.
\begin{lemma} \label{lemma:Por_minimizer}
    Let $\z \in \NN$ be a fixed dual nuisance coordinate and let $\pz = (\bz,\z)$ be a minimizer of $\left. L \right|_{\HHH_{\pz}}$.
    Then
    \begin{align} \label{eq:Por_minimizer}
        \Por(\pz) = 0
    \end{align}
    holds.
    Moreover, if $L$ is strictly convex on the leaf $\HHH_{\pz}$, then the condition (\ref{eq:Por_minimizer}) is also sufficient for $\pz$ being a minimizer.
\end{lemma}
\begin{proof}
    This follows directly from the representation of the score $\Por = \dd_{\b} L(\b,\z)$ in the mixed coordinate system (\ref{eq:score_mixed}).
\end{proof}
Next, we establish the central lemma of this section which quantifies how the Amari-Chentsov tensor controls the change of the score along an arbitrary smooth curve on the probability manifold.
\begin{lemma} \label{lemma:Por_evolution}
    Let $\gamma: [0,1] \longrightarrow \PO, \gamma(t) = (\b_t,\z_t)$ be a smooth curve on the probability manifold.
    The transport equation for the orthogonal score along the curve is
    \begin{align} \label{eq:por_transport}
        \ca_{\dot{\gamma}(t)} \Por = \gl (\h(\dot{\b}_t), \h(\cdot)) - C(\dot{\gamma}(t),\h(\cdot),\gleen \z_t ),
    \end{align}
    where $\h$ is the horizontal lift (\ref{eq:horizontal_lift}) and $C$ is the Amari-Chentsov tensor (\ref{eq:AC_tensor}).
\end{lemma}
\begin{proof}
    As in (\ref{eq:Neyman_test}), we have
    \begin{align}
    \left\langle \ca_{X} \Por, \chi \right\rangle = \gl \left(X,\h(\chi) \right) + \left\langle \dd L, (\ca_X \h)(\chi) \right\rangle
    \end{align}
    for a target vector field $\chi$ with constant components in the primal affine coordinates and for any $X \in \XX(\PO)$

    Specializing to $X = \dot{\gamma}(t)$ along the curve, its vertical component in the first term vanishes, and we obtain the Hessian term in (\ref{eq:por_transport}).

    It remains to express the second term via $C$: Differentiating the expression $\gl(\h(\chi),\xi) = 0$ with respect to $X$ (where $\xi$ is a vertical vector field) yields $0 = (\ca_X \gl)(\h(\chi),\xi) + \gl ((\ca_X \h)(\chi),\xi) + \gl(\h(\chi),\ca_X \xi)$.
    The last term vanishes as the vertical bundle is preserved by $\ca$, cf. Footnote \ref{foot:vertical_bundle}.
    Hence, we obtain
    \begin{align} \label{eq:gl_C}
         \gl \left((\ca_X \h)(\chi),\xi \right) = - C\left(X,\h(\chi),\xi\right), \quad \xi \in \Gamma(\V).
    \end{align}
    Rewriting the bilinear pairing $\left\langle \dd L, \tilde{\xi} \right\rangle = \gl\left(\tilde{\xi}, \gleen \dd_{\n} L\right)$ for $\tilde{\xi} \in \Gamma(\V)$ and using $(\ca_X \h)(\chi) \in V$ (cf. the proof of Theorem \ref{thm:Neyman_L}) as well as the relation (\ref{eq:gl_C}) yields
    \begin{align}
        \left\langle \dd L, (\ca_X \h)(\chi)  \right\rangle &= \gl\left((\ca_X \h)(\chi) , \gleen \dd_{\n} L\right) \\
        &= - C\left(X,\h(\chi), \gleen \dd_{\n} L \right).
    \end{align}
    Specializing this expression to the vector field $X = \dot{\gamma}(t)$ along the curve completes the proof.
\end{proof}
Note that the lemma gives a quantification of the failure of Neyman orthogonality of the orthogonalized score to hold in (\ref{eq:Neyman_test}) away from the profile curve in terms of the Amari-Chentsov tensor.
Integrating the identity (\ref{eq:por_transport}) yields the following corollary.
\begin{corr} \label{corr:int}
    Let $\gamma: [0,1] \longrightarrow \PO, \gamma(t) = (\b_t,\z_t)$ be a smooth curve on the probability manifold, and identify the cotangent spaces $T^*_{\gamma(t)} \B$ along the curve by $\ca$-parallel transport.
    Then
    \begin{align} \label{eq:por_transport_int}
         \Por(\gamma(1)) - \Por(\gamma(0)) = \int_0^1 \gl (\h(\dot{\b}_t), \h(\cdot)) - C(\dot{\gamma}(t),\h(\cdot),\gleen \z_t ) \dd t
    \end{align}
    holds.
\end{corr}

\subsection{Higher-order orthogonalization} \label{sec:higher_order_orth}

Moreover, via the following corollary this lemma links information geometry to higher-order Neyman orthogonality, which is defined via the vanishing of the first $k$th derivatives of the orthogonal score with respect to the nuisance components \cite {MackeySyrgkanisZadik2018,BonhommeJochmansNeweyWeidner2026Moments}.
\begin{corr}
    For a horizontal vector field $\chi$ and vertical vector fields $\xi,\zeta$, the second order nuisance perturbation of the orthogonal score at the truth is controlled by the Amari-Chentsov tensor as
    \begin{align} \label{eq:corr_second_roder}
        \left\langle \ca^2 \Por[\xi,\zeta],\chi \right\rangle_{\po} = - C_{\po} (\xi,\h(\chi),\zeta).
    \end{align}
\end{corr}
\begin{proof}
Lemma \ref{lemma:Por_evolution} gives $\left\langle \ca_{\xi} \Por, \chi \right\rangle = C(\xi,\h(\chi),\gleen \dd_{\n} L)$ for a vertical vector field $\xi$.
Differentiating this along $\zeta$ and evaluating at the truth
\begin{align} \label{eq:C_po}
    \left\langle \ca_{\zeta} \ca_{\xi} \Por, \chi \right\rangle_{\po} = - C_{\po}\left(\xi,\h(\chi),\gleen \ca_{\zeta} \dd_{\n} L\right).
\end{align}
The other terms vanish because $\left\langle \ca_{\xi} \Por, \chi \right\rangle_{\po} =0$ and because $\dd_{\n} L(\po) =0$.
Because $\ca$ preserves the vertical bundle, we have $\ca_{\zeta} \dd_{\n} L = \glee(\zeta,\cdot)$, and hence the right hand side in (\ref{eq:C_po}) is $-C_{\po}(\xi,\h(\chi),\zeta)$ as claimed.
Finally, the tensor on the left hand side in (\ref{eq:corr_second_roder}) is $\ca^2 \Por[\xi,\zeta] = \ca_{\zeta} \ca_{\xi} \Por - \ca_{\ca_{\zeta}\xi} \Por$.
Because $\ca$ preserves the vertical bundle, the second term vanishes at the truth by Neyman orthogonality.
\end{proof}
The corollary establishes an information-geometric characterization of the second-order nuisance perturbation of the orthogonal score in terms of the Amari–Chentsov cubic tensor.
In particular, its restriction to $\V_{\po} \otimes \HH_{\po} \otimes \V_{\po}$ determines the leading quadratic sensitivity to nuisance displacements and therefore constitutes the geometric obstruction to second-order Neyman orthogonality.
Its vanishing at the truth is necessary and sufficient for second-order Neyman orthogonality.
Recalling that local Neyman orthogonality is a result of changing the nuisance foliation from primal to dual coordinates, one might wonder whether further deformation of the foliation can decouple the target estimation from the nuisance estimation even further.
Locally, the answer is positive, as we now demonstrate.
\begin{proposition}[Higher-order orthogonalization] \label{prop:higher-order}
    Let $\K(\b):= \sqrt{\gleen_{(\b,0)}}$ be the positive definite square root of Hessian nuisance block in $(\b,\z)$ coordinates.
    Define the tilted mixed coordinate system as
    \begin{align} \label{eq:w_transform}
        (\b,\w),\quad \w:=  \K(\b)\z,
    \end{align}
    and define the tilted horizontal foliation $\wt{\HHH}_{\w}$ as the constant-$\w$ level sets, with the associated horizontal lift $\wt{\h}$, and the tilted score as
    \begin{align}
        \wt{\P}^{\text{orth}}(\chi) := \dd L\left(\wt{\h}(\chi)\right).
    \end{align}
    Then the tilted horizontal distribution agrees with the original one on the leaf $\z=0$, and the orthogonality conditions
    \begin{align}
        \label{eq:w_orth_1}
        &\left\langle \ca_{\xi} \wt{\P}^{\text{orth}},\chi \right\rangle_{\po} = 0 \\
        \label{eq:w_orth_2}
        &\left\langle \ca^2 \wt{\P}^{\text{orth}}[\xi,\zeta],\chi \right\rangle_{\po} = 0
    \end{align}
    hold for all $\chi \in \Gamma(\HH), \xi,\zeta \in \Gamma(\V)$.
    Hence, the unique local horizontal minimizer $p_{\w} = (\b_{\w},\w)$ near $\po$ satisfies
    \begin{align} \label{eq:w_orth_3}
        \b_{\w} - \b_0 = \mathcal{O}\left( \| \w\|^3 \right).
    \end{align}
\end{proposition}
\begin{proof}
    The loss $L$ in mixed coordinates is given by $L(\b,\z) = L(\b,\n(\b,\z))$ and satisfies $\dd_{\z} L = \gleen_{(\b,\z)} (\z,\cdot)$.
    The Taylor expansion around the reference leaf yields
    \begin{align}
        L(\b,\z) = L(\b,0) + \frac{1}{2} \gleen_{(\b,0)} (\z,\z) + \mathcal{O}\left( \| \z\|^3 \right).
    \end{align}
    Since $ \gleen_{(\b,0)}$ is positive definite, the transformation (\ref{eq:w_transform}) defines a smooth local coordinate system.
    In these coordinates, the loss becomes
    \begin{align}
        L(\b,\w) &= L(\b,\z = \K(\b)^{-1}\w) \\
        &= L(\b,0) + \frac{1}{2} \|\w\|^2 + \mathcal{O}\left( \| \w\|^3 \right)
    \end{align}
    and therefore
    \begin{align}
        \wt{\P}^{\text{orth}}(\b,\w) &= \dd_{\b} L(\b,\z=0) +  \mathcal{O}\left( \| \w\|^3 \right) \\
        &= \Por(\b,\z=0) + \mathcal{O}\left( \| \w\|^3 \right).
    \end{align}
    This implies (\ref{eq:w_orth_1}) via Neyman orthogonality $\Por(\b,\z=0)$ and the vanishing of the second-order contribution of $\w$ implies (\ref{eq:w_orth_2}) and therefore (\ref{eq:w_orth_3}).
\end{proof}

\begin{figure}[h]
\centering
\includegraphics[width=0.9\textwidth]{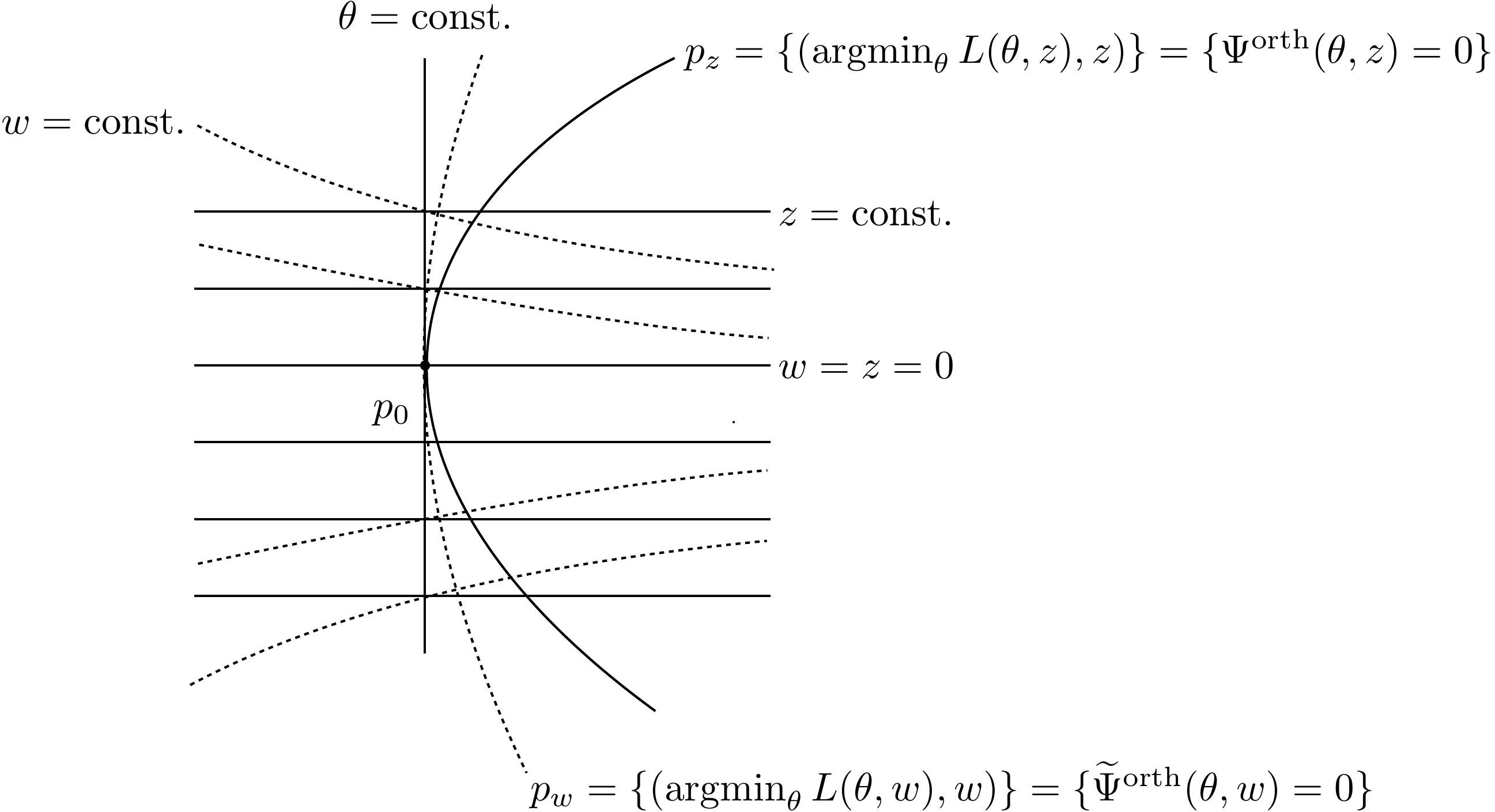}
\caption{{\bf Intuition of higher-order orthogonalization.}
Higher-order orthogonalization is as extension of the approach sketched in Figure \ref{fig2}, by further deforming the foliations with parameters $\n \mapsto \z \mapsto \w$ such that minimization of $L$ along leaves with constant $\w$ further reduces the order to which nuisance errors enter into target estimation.
}
\label{fig5}
\end{figure}
\begin{remark}
In the case of the geometry based on moment conditions via the quadratic criterion $Q$, cf. Section \ref{sec:Q_local}, the dependence of the Amari-Chentsov tensor $\ca \gq$ on the tensor $\Om$ via (\ref{eq:gq_explicit}) can be used to achieve higher-order debiasing by appropriate choices of $\Om$.
The calculations are lengthy but straightforward, and we leave them to the interested reader.
\end{remark}
The geometric intuition of higher-order orthogonalization is sketched in Figure \ref{fig5}.
We note that the higher-order deformations of the horizontal foliation generally do not give rise to a dually flat geometry on the probability manifold and thereby lose the features which Sections \ref{sec:L_global_prelim}-\ref{sec:transport_of_score} are based upon.
Moreover, the tilting generally cannot provide a global geometry suitable to achieve the conditions for global Neyman orthogonality discussed in Section \ref{sec:global_Neyman}.
However, locally, more advanced tilting procedures can be constructed to achieve even higher-order Neyman orthogonality and as such they provide a geometric basis for existing work in this field \cite{MackeySyrgkanisZadik2018,BonhommeJochmansNeweyWeidner2026Moments}.

\paragraph{Background on higher-order debiasing.}
Higher-order approaches to reducing nuisance-induced estimation bias have a substantial history.
Higher-order influence functions for nonlinear functional estimation and higher-order estimating equations in high-dimensional models were investigated in \cite{RobinsEtAl2008HOIF,RobinsEtAl2017HigherOrder}.
The development of double/debiased machine learning based on Neyman-orthogonal scores and cross-fitting \cite{chernozhukov2018double} brought renewed attention to the construction of orthogonal estimating equations.
Higher-order orthogonal moments and their limitations in partially linear models were studied in \cite{MackeySyrgkanisZadik2018}.
More recently, estimating equations orthogonal to arbitrary prescribed order for incidental-parameter problems were developed in \cite{BonhommeJochmansWeidner2026Incidental}, while first-order, higher-order, and full orthogonality through projections in likelihood models were investigated in \cite{BonhommeJochmansWeidner2026Likelihood}.
Higher-order orthogonal moments for moment-condition models, including GMM-type settings, were developed in \cite{BonhommeJochmansNeweyWeidner2026Moments}.
Second-order orthogonal triple/double-debiased Lasso estimators and recursive corrections for more general Z-estimation problems were proposed in \cite{ChetverikovEtAl2026TripleLasso}.\\

\noindent We now move to the geometry away from the truth.

\subsection{Finite response theory} \label{sec:fin_response}

Based on Lemma \ref{lemma:Por_evolution}, we analyze the response of target estimation to finite displacements of the nuisance parameters.
The transport of the orthogonal score according to (\ref{eq:por_transport}) can be decomposed into horizontal and vertical contributions induced by the splitting
\begin{align} \label{eq:dot_gamma_split}
    \dot{\gamma}(t) = \h(\dot{\b}_t) + v_t, \quad v_t \in \V_{\gamma(t)}
\end{align}
as
\begin{align} \label{eq:por_transport_split}
        \ca_{\dot{\gamma}(t)} \Por = S(\dot{\b}_t,\cdot)  - C\left(v_t,\h(\cdot),\gleen \z_t \right),
\end{align}
with the adjusted Schur complement\footnote{
In the mixed coordinate system $(\b,\z)$ this tensor is represented by the Hessian
\begin{align}
    S_{(\b,\z)} = \frac{\partial^2 L(\b,\z)}{\partial \b \partial \b}.
\end{align}
Because the mixed coordinate system is not affine, this does not define a Hessian metric in the sense of Hessian geometry.
Even though the Schur complement $\gl(\h(\cdot),\h(\cdot))$ is positive definite, $S$ will not be positive definite in general.
}
\begin{align}
    S(\chi_1,\chi_2) := \gl(\h(\chi_1),\h(\chi_2)) - C\left( \h(\chi_1),\h(\chi_2), \gleen \dd_{\n} L \right)
\end{align}
quantifying the horizontal transport and $C\left(v_t,\h(\cdot),\gleen \z_t \right)$ the vertical one.
Note that on the horizontal leaf $\HHH_0$, the adjusted Schur complement is equal to the Schur complement $\gl(\h(\chi_1),\h(\chi_2))$ and the contribution of the tensor $C$ vanishes in (\ref{eq:por_transport_split}).
Along a curve of horizontal minimizers, the two tensors in (\ref{eq:por_transport_split}) counteract each other, which allows us to quantify the change in the target parameter induced by a finite nuisance displacement as follows.
\begin{theorem} \label{thm:displacement_1}
    Let $\gamma: [0,1] \longrightarrow \PO, \gamma(t) = (\b_t,\z_t)$ be a smooth curve of horizontal minimizers on the probability manifold, i.e.,
    \begin{align}
        \gamma(0) = \po, \quad \gamma(t) = \argmin_{p \in \HHH_{\z_t}} L(p)
    \end{align}
    for all $t\in [0,1]$.
    Moreover, assume that the adjusted Schur complement $S$ is positive definite along $\gamma$.
    Then the target displacement satisfies
    \begin{align} \label{eq:displacement_1}
        \b_1 - \b_0 = \int_0^1 S^{-1}_{\gamma(t)} C_{\gamma(t)} \left(v_t,\h(\cdot),\gleen \z_t \right) \dd t,
    \end{align}
    where $v_t$ is the vertical component of $\dot{\gamma}(t)$ and $S^{-1}_{\gamma(t)}$ denotes the inverse of the isomorphism $S_{\gamma(t)}: T_{\b_t} \B \longrightarrow T^*_{\b_t} \B$.
    For the integration, the identification $T_{\b_t} \B \simeq T_{\b_t'} \B$ for all $t,t' \in [0,1]$ provided by the affine connection $\ca$ is used.
\end{theorem}
\begin{proof}
    According to Lemma \ref{lemma:Por_minimizer}, the orthogonal score vanishes along the curve and hence $\ca_{\dot{\gamma}(t)} \Por = 0$.
    Using the decomposition (\ref{eq:por_transport_split}) based on Lemma (\ref{lemma:Por_evolution}) this implies
    \begin{align}
        S_{\gamma(t)} (\dot{\b}_t,\cdot) = C_{\gamma(t)} \left(v_t,\h(\cdot),\gleen \z_t \right).
    \end{align}
    Note that $C_{\gamma(t)} \left(v_t,\h(\cdot),\gleen \z_t \right)$ is an element of $T^*_{\b_t} \B$, and since $S_{\gamma(t)}$ is positive definite, it is invertible and gives an isomorphism $S_{\gamma(t)}^{-1} :T_{\b_t}^* \B \longrightarrow T_{\b_t} \B$.
    This yields the speed of the target displacement as
    \begin{align}
        \dot{\b}_t = S^{-1}_{\gamma(t)} C_{\gamma(t)} \left(v_t,\h(\cdot),\gleen \z_t \right).
    \end{align}
    Finally, the identification of the tangent spaces $T_{\b_t} \B$ via the affine connection $\ca$ and integration gives the desired result.
\end{proof}
Moreover, the theorem has a variant in which we replace the requirement for a curve of minimizers by the existence of the minimizer $\pz$ on $\Hz$ for a given dual displacement $z$.
This gives details to the variational setup discussed in the beginning of this section and in Figure \ref{fig4}.
\begin{theorem}[Finite target displacement by horizontal and vertical transport]
\label{thm:displacement_2}
For a fixed dual nuisance displacement $z$, assume that the minimizer $\pz = \argmin_{p \in \HHH_{\z_t}} L(p)$ exists and is unique with coordinates $\pz = (\bz,\z)$.
Let $\rz = (\bz,0)$ be the intersection point between the vertical leaf $\VV_{\bz}$ and the horizontal leaf $\HHH_{0}$, and let $\gh: [0,1] \longrightarrow \PO$ be the $\b$-linear horizontal interpolation $\gh(t) = (\b_0 + t\db,0), \db = \bz - \b_0$ between $\po$ and $\rz$.
Then the finite target displacement satisfies
\begin{align} \label{eq:displacement_2}
    \bz - \b_0 = \Sigma^{-1}_0 \Por(\rz),
\end{align}
where $\Sigma^{-1}_0: T_{\b}^* \B \longrightarrow T_{\b} \B$ is inverse of the averaged Schur complement
\begin{align}
    \Sigma_0:  = \int_0^1 S_{\gh(t)} \dd t,\quad \Sigma_0(v,w) := \int_0^1 \gl_{\gh(t)}(\h(v),\h(w)) \dd t,
\end{align}
with the integration carried out the identification of the tangent and cotangent spaces along the curve via the affine connection $\ca$.\\

\noindent Moreover, $\Por(\rz)$ has the integral representation
\begin{align} \label{eq:Por_rz}
    \Por(\rz) = \int_0^1 C_{\gv(t)} \left( \dot{\gv}(t),\h(\cdot),\gleen \z_t \right) \dd t,
\end{align}
where $\gv: [0,1] \longrightarrow \PO, \gv(t) = (\bz,\z_t)$ is any smooth vertical curve between $\gv(0) = \rz$ and $\gv(1) = \pz$.
\end{theorem}
\begin{proof}
    The representation (\ref{eq:Por_rz}) follows directly from Corollary \ref{corr:int} and $\Por(\pz)=0$ (Lemma \ref{lemma:Por_minimizer}).
    To obtain (\ref{eq:displacement_2}), we apply Corollary \ref{corr:int} to the curve $\gh$ to obtain
    \begin{align}
        \Por(\rz) - \Por(\po) = \int_0^1 S_{\gh(t)}(\dot{\b}_t,\cdot) \dd t.
    \end{align}
    The fact that $\dot{\b}_t = \db$ for all $t \in [0,1]$ together with identification of (co)tangent spaces along $\gh$ via $\ca$ and the vanishing $\Por(\po) = 0$ lets us write $\Sigma_0(\db,\cdot) = \Por(\rz)$.
    The positive definiteness of $S$ on $\HHH_0$ implies positive definiteness and thus invertibility of $\Sigma_0$ which yields the desired relation (\ref{eq:displacement_2}).
\end{proof}
\begin{remark}
    Equivalently, one can exchange the order of horizontal and vertical integration by using a vertical curve with $\gv(0) = \po$ and $\gv(1) = \qz$ and the horizontal curve ${\gh(t) = (\b_0 + t\db,\z)}$ between $\qz:=(\b_0,\z)$ and $\pz$.
    The analogous calculation then yields
    \begin{align}
        \bz - \b_0 = - \Sigma^{-1}_{\z} \Por(\qz),
    \end{align}
    where $\Sigma_{\z}$ is averaged adjusted Schur complement along the horizontal curve.
    In this case, the theorem requires the additional assumption of $\Sigma_{\z}$ to be invertible.
\end{remark}
\begin{remark}
    Whereas learning the whole geometry around $\po$ is algorithmically unfeasible, the inverse of the averaged Schur complement $\Sigma^{-1}_{\z}$ is a linear algebraic object and thus a viable target for ML algorithms.
\end{remark}

\paragraph{Finite errors in double/debiased machine learning}

Theorem \ref{thm:displacement_2} has an immediate application to the error analysis in theoretical machine learning.
In double/debiased machine learning (DML), machine learning techniques are used for the empirical estimation of the nuisance parameter $\hn = \n_0 + \dn$ independently of the target parameter which is then estimated via the orthogonalized score \cite{chernozhukov2018double}.
The nuisance parameter alone does not determine the horizontal leaf of the foliation.
However, solving the estimating equation
\begin{align}
    \Por \left(\hb,\hn\right) = 0
\end{align}
for $\hb$ gives the horizontal leaf as
\begin{align}
    \hz = \dd_{\n} L \left(\hb,\hn\right).
\end{align}
Then Theorem \ref{thm:displacement_2} gives an exact characterization of the target error
\begin{align} \label{eq:DML_displacement}
    \hb - \b_0 = \Sigma^{-1}_0 \int_0^1 t C_{\gv(t)} \left(\h(\cdot),v_t,v_t\right) \dd t
\end{align}
by choosing $\gv(t) = \left(\hb, t\hz \right)$ and thus $v_t = \gleen_{\gv(t)} \hz$.
Equation (\ref{eq:DML_displacement}) provides an exact characterization of the finite target estimation error in terms of the accumulated mixed cubic-tensor contribution and the inverse averaged Schur complement.
In particular, if $\Sigma_0 \succeq mI$, the mixed cubic tensor satisfies $\|C(h(\cdot),v,v)\|\leq c \|v\|^2$, and $\|\gleen \|\leq k$ along the corresponding integration paths, then we obtain the familiar quadratic suppression of nuisance estimation errors in DML
\begin{align} \label{eq:suppression_DML}
    \| \hb - \b_0 \| \leq \frac{c k^2 }{2m} \| \hz\|^2.
\end{align}
Thus, the positive definiteness of the averaged Schur complement controls the target response, while the mixed cubic tensor quantifies its sensitivity to finite nuisance displacements. In particular, the estimate yields quadratic robustness without requiring an expansion around the true point.
To express the bound (\ref{eq:suppression_DML}) in primal nuisance coordinates, recall that the local correspondence between the estimated nuisance parameter and its associated horizontal leaf satisfies $\hz = [\glee]_{\po} \dn + \mathcal{O}\left( \| \dn\|^2 \right)$.
Hence, for sufficiently small $\dn$, there exists an $l >0$ such that $\| \hz \| \leq l \| \dn \|$ which yields
\begin{align} \label{eq:suppression_DML_2}
    \| \hb - \b_0 \| \leq \frac{c k^2 l^2}{2m} \| \hn - \n_0 \|^2.
\end{align}
\begin{remark}
    The geometric derivation of the finite displacement formula (\ref{eq:DML_displacement}) requires to work in the mixed coordinate system $(\b,\z)$ and could not be so cleanly formulated in the primal coordinate system $(\b,\n)$.
    The reason is that the difference in dual nuisance coordinates between fibers is constant when moving the target coordinates while the difference in primal nuisance coordinates is not, which would require us to work with the full expression (\ref{eq:por_transport_split}) for the evolution of the score thus preventing the split into horizontal and vertical contributions.
    More importantly, moving along the horizontal leaves naturally corresponds to Neyman orthogonalized estimation techniques.
\end{remark}
We also determine the exact leading order of (\ref{eq:suppression_DML_2}) by expanding the integral in (\ref{eq:DML_displacement}) around $\po$ as
\begin{align}
    \int_0^1 t C_{\gv(t)} \left(\h(\cdot),v_t,v_t\right) \dd t = \frac{1}{2}C_{\po} \left(\h(\cdot),\gleen_{\po} \hz,\gleen_{\po} \hz\right) + \mathcal{O}\left( \| \hz\|^3 \right).
\end{align}
Since $\Sigma_0 = S_{\po} + \mathcal{O}\left( \| \hb - \b_0 \| \right)$, the exact identity (\ref{eq:DML_displacement})  establishes $\hb - \b_0 = \mathcal{O}\left( \| \hz\|^2 \right)$.
Using the relation $\hn = \n\left(\hb,\hz\right)$, we obtain $\gleen_{\po} \hz = \dn +  \mathcal{O}\left( \| \dn\|^2 \right)$ and hence the expansion
\begin{align} \label{eq:error_finite_2}
    \hb - \b_0 = \frac{1}{2} S_{\po}^{-1} C_{\po} \left(\h(\cdot),\dn,\dn\right) + \mathcal{O}\left( \| \dn\|^3 \right).
\end{align}
Equation (\ref{eq:error_finite_2}) shows that the leading nuisance-induced target error is quadratic in the nuisance estimation error, with its magnitude and direction determined by the mixed cubic tensor $C$ and the inverse Schur complement $S_{\po}^{-1}$.

In this section, we have illustrated how the classical estimation theory in DML can be derived and linked to the information geometry induced by the $L$-function.
To derive these results, we have worked with coordinate changes and the associated dually flat structure while leaving the $L$-function untouched.
However, as discussed in the end of Section \ref{sec:higher_order_orth}, debiasing with such purely geometric methods can in general be only achieved locally.
We now move to the true globalization of orthogonalization which involves modifications of the $L$-function itself and of the associated scores.

\subsection{Global Neyman orthogonality} \label{sec:global_Neyman}

Theorems \ref{thm:displacement_1} and \ref{thm:displacement_2} provide exact closed expressions for the displacement of the minimizing target parameter caused by a finite displacement of the (dual) nuisance parameter.
In particular, the vanishing of the tensor $C$ implies the vanishing of the estimation error via (\ref{eq:displacement_1}) or (\ref{eq:displacement_2}).
The geometry has enough rigidity for the inverse to hold:
\begin{lemma} \label{lemma:global_orthogonality}
    Let $U$ be neighborhood of $\po = (\b_0,0)$ such that it is vertically star-shaped around the reference leaf $\HHH_{0}$ in the mixed coordinates $(\b,\z)$.
    Then the following conditions are equivalent:
    \begin{align}
        \ca_{\xi} \Por = 0 \quad \forall \xi \in \Gamma(U,\V) \Longleftrightarrow C = 0 \textrm{ on }\Gamma(U,\V \otimes \HH \otimes \V).
    \end{align}
    In particular, either condition implies that the orthogonal score is independent of nuisance displacements within $U$:
    \begin{align}
        \Por(\b,\z) = \Por(\b,0), \qquad(\b,\z)\in U.
    \end{align}
\end{lemma}
\begin{proof}
    The sufficiency of the condition $C = 0$ has been established above, and it remains to prove the necessity.
    By Lemma \ref{lemma:Por_evolution}, $\ca_{\xi} \Por = 0$ implies
    \begin{align}
        C(\xi,\h(\chi),w)=0
    \end{align}
    for all $\xi \in \Gamma(U,\V),\h(\chi) \in \Gamma(U,\HH)$ and $w = \gleen z$.
    Using (\ref{eq:gl_C}) and the symmetry of $C$ we obtain
    \begin{align}
        0 = - C(w,\h(\chi),\xi) = \gl \left((\ca_w \h)(\chi),\xi \right).
    \end{align}
    Since $\xi$ is arbitrary and $(\ca_w \h)(\chi)$ is vertical (see the argument in the proof of Theorem \ref{thm:Neyman_L}), the nondegeneracy of $\gl$ implies $(\ca_w \h)(\chi) = 0$.
    For any $(\b,\z) \in U$, consider the vertical curve $\gamma(t) = (\b,t\z)$.
    Along this curve, $w_{\gamma(t)} = t \dot{\gamma}(t)$, and hence $\ca_{\dot{\gamma}(t)} \h(\chi) = 0$ for $t >0$.
    The horizontal lift is therefore $\ca$-parallel long every such curve.
    Since $U$ is vertically star-shaped, its value throughout each vertical slice is the parallel extension of its value at $\z=0$.
    This implies $\ca_{\zeta} \h(\chi) = 0$ for all $\zeta \in \Gamma(U,\V)$, and using (\ref{eq:gl_C}) again, we obtain the desired vanishing condition
    \begin{align}
        0 = \gl \left((\ca_{\zeta}  \h)(\chi),\xi \right) = C(\zeta,\h(\chi),\xi).
    \end{align}
\end{proof}
The considerations in this section naturally lead to the following definition of global Neyman orthogonality
\begin{definition}[Exact global Neyman orthogonality] \label{def:Neyman_global}
    The score $\Por$ obeys exact Neyman orthogonality in a neighborhood $U$ of $\po = (\b_0,0)$ if and only if
    \begin{align}
        \ca_{\xi} \Por = 0
    \end{align}
    for all $\xi \in \Gamma(U,\V)$ on $U$.
\end{definition}
\begin{remark}
    This definition is equivalent to covariant Neyman orthogonality as defined in Definition \ref{def:covariant_Neyman}, imposed throughout $U$.
    The term exact global orthogonality emphasizes that the orthogonalized score is independent of nuisance displacements, rather than merely insensitive to them to first order at the truth.
\end{remark}
We finish the exploration of the likelihood-induced geometry by proposing three modifications which achieve exact global Neyman orthogonality.
In Proposition \ref{prop:orthogonality_Psi} we construct a modification of the Neyman orthogonalized score which guarantees global Neyman orthogonality.
This is in line with the classical orthogonalization procedure where the score is modified based on the rank 2 tensor $\gl$.
Because the global geometry is controlled by the rank 3 tensor $C$, we utilize it in our modification.
In Proposition \ref{prop:L_deformation} we follow a different approach by modifying the underlying geometry itself through appropriate modifications of the likelihood function $L$.
Finally, in Proposition \ref{prop:Om_deformation}, we treat the geometry based on the quadratic criterion and derive an algebraic condition on the moment-weighting tensor that guarantees exact Neyman orthogonality.
\begin{proposition}[Global orthogonalization via modified scores] \label{prop:orthogonality_Psi}
    Let $U\subset \PO$ be a neighborhood of $\po$, vertically star-shaped about the leaf $\HHH_0$ in the mixed coordinates $(\b,\z)$.
    Then there exists a correction to the orthogonal score $\Por$ which satisfies exact Neyman orthogonality throughout $U$.
    More precisely, for every $p=(\b,\z) \in U$, consider the vertical curve $\gp:[0,1] \longrightarrow U, \gp(t) = (\b,t\z)$.
    Define the bilinear operator $\A_p: \V_{\b}^* \times \V_{\b}^* \longrightarrow T^*_{\b} \B$ via
    \begin{align}
        \A_p(x,y) := \int_0^1 t C_{\gp(t)} \left( \h(\cdot),\gleen_{\gp(t)}x,\gleen_{\gp(t)}y\right) \dd t.
    \end{align}
    Then the globally corrected score
    \begin{align}
        \Pe(\b,\z) := \Por(\b,\z) + \A_p(\z,\z)
    \end{align}
    satisfies global Neyman orthogonality throughout $U$, i.e., $\Pe(\b,\z) := \Por(\b,0)$ and therefore $\ca_{\xi}  \Pe(\b,\z) = 0$ for all $\xi \in \G(U,\V)$.
\end{proposition}
\begin{proof}
    Applying Corollary \ref{corr:int} to the curve $\gp$ yields $\Por(\b,\z) - \Por(\b,0) = - \A_p(\z,\z)$, which proves the claim.
\end{proof}
\begin{remark}
    Note that the operator $\A_p$ is bilinear for each fixed point $p$, however, as established above, it has a nonlinear dependence on the dual nuisance coordinate of the base point $p$.
    The value of the construction therefore lies not in its immediate applicability to debiasing algorithms but in providing a mechanism with an underlying geometry of exact global debiasing.
    This can be used to theoretically understand error propagation and to construct global near-debiasing algorithms based on approximations of $\A_p$.
\end{remark}
Lemma \ref{lemma:global_orthogonality} suggests to study deformations of the $L$-function of the form $\wL := L + R$ such that the induced geometry satisfies exact global Neyman orthogonality on $U$ by requiring the partial vanishing of the deformed Amari-Chentsov tensor $\wC := C + \nabla^2 \dd R$ as
\begin{align} \label{eq:C_tilt}
    (C + \nabla^2 \dd R)(\chi,\xi,\zeta) = 0
\end{align}
for all $\xi,\zeta \in \G(U,\V)$ and $\chi \in \G\left(U,\wt{\HH}\right)$.
Note that this approach does not merely deform $L$ but changes the whole geometry of $\PO$.
We state this approach in the following proposition and reformulate the condition (\ref{eq:C_tilt}) as a partial differential equation for $R$ without discussing the existence, uniqueness, or properties of its solutions.
\begin{proposition}[Global orthogonalization via $L$-deformation] \label{prop:L_deformation}
    Let $U\subset \PO$ be a neighborhood of $\po$.
    Consider a smooth modification of the $L$-function
    \begin{align}
        \wL := L + R
    \end{align}
    where $R: U \longrightarrow \R$ is sufficiently regular and the modified Hessian metric $\wg = \ca \dd \wL$ is positive definite on $U$.
    Let $V$ be the vertical bundle and let
    \begin{align}
        \wH := V^{\wg}, \qquad \wt{C}:= \ca \wg = C + \nabla^2 \dd R, \qquad \wPor := \dd \wL \circ \wh
    \end{align}
    denote the corresponding horizontal bundle, the Amari-Chentsov tensor, and the canonical orthogonal score.
    Moreover, assume that $U$ is vertically star-shaped in the deformed dual nuisance coordinates
    \begin{align}
        \wz := \dd_{\n} \wL
    \end{align}
    around the fiber $\wH_0$.

    Then, $\wPor$ satisfies exact global Neyman orthogonality on $U$ if and only if $R$ satisfies the following system of partial differential equations
    \begin{align} \label{eq:R_PDE}
        0 = R_{\b^i \n^a \n^b} + C_{\b^i \n^a \n^b} - \sum_{cd} \left( \left[ \glee + R_{\n \n} \right]^{-1}\right)^{cd} \left(\gl_{\n^d \b^i} + R_{\n^d \b^i} \right) \left(C_{\n^c \n^a \n^b} + R_{\n^c \n^a \n^b} \right)
    \end{align}
    for all target indices $i$ and nuisance indices $a,b$.
    Here, the subscripts of $R$ denote the partial derivatives with respect to the subscripted coordinates.
    In addition, if $R$ satisfies
    \begin{align}
        \dd R(\po) = 0,
    \end{align}
    then the orthogonal score $\wPor$ identifies the target parameter $\b_0$ on $U$ independently of the nuisance displacements.
\end{proposition}
\begin{proof}
    The differential equation is equivalent to the condition (\ref{eq:C_tilt}) which is equivalent to global Neyman orthogonality according to Lemma \ref{lemma:global_orthogonality}.
    More precisely, the horizontal lift is given by
    \begin{align}
        \wh\left(\frac{\partial}{\partial \b^i}\right) = \frac{\partial}{\partial \b^i} - \sum_{cd} \left( \left[ \glee + R_{\n \n} \right]^{-1}\right)^{cd} \left(\gl_{\n^d \b^i} + R_{\n^d \b^i} \right) \frac{\partial}{\partial \n^c}.
    \end{align}
    Since the vertical coordinate fields are $\ca$-parallel, we obtain
    \begin{align} \label{eq:R_explicit}
        \wC \left( \wh\left(\frac{\partial}{\partial \b^i}\right), \frac{\partial}{\partial \n^a}, \frac{\partial}{\partial \n^b} \right) = \ca_{\wh\left(\frac{\partial}{\partial \b^i}\right)} \wg \left( \frac{\partial}{\partial \n^a}, \frac{\partial}{\partial \n^b} \right) = \wh\left(\frac{\partial}{\partial \b^i}\right) \left(\gl_{\n^a \n^b} + R_{\n^a \n^b} \right),
    \end{align}
    which is the expression on the right hand side of (\ref{eq:R_PDE}).
    Therefore, the vanishing of $\wC$ on $\Gamma\left(U,\wH \otimes \V \otimes \V\right)$ is equivalent to the stated differential equation.
    Furthermore, the condition $\dd R(\po) = 0$ ensures that the deformation does not shift global minimizer.
\end{proof}
\begin{remark}\label{rmk:const_gee}
    The differential equation has a rather straightforward geometric interpretation.
    Note that the horizontal lift of a target vector field is a differentiation with respect to that vector field with fixed $\wz$.
    Hence, the vanishing of the expression (\ref{eq:R_explicit}) means the vanishing of the nuisance components of the metric $\wg$ along the deformed horizontal leaves $\wH_{\wz}$:
    \begin{align}
        \left. \frac{\partial \wg_{\n^a \n^b}}{\partial \b^i} \right|_{\wz} = 0
    \end{align}
    In other words, the deformed vertical metric must remain constant along the deformed horizontal leaves, when expressed in primal-affine vertical coordinates.
    In particular, the condition implies that, locally, the deformed horizontal leaves are vertical translates of the reference leaf in primal-affine coordinates, suggesting the possibility of reconstructing the foliation from a single reference leaf.
\end{remark}
We now assume that $L$ is of the specific form $Q = \frac{1}{2} \left\langle M, \Omi M \right\rangle$, cf. Section \ref{sec:Q_local} and provide an orthogonalization procedure based on an algebraic condition for $\Om$.
\begin{proposition} \label{prop:Om_deformation}
    Let $U \subset \PO$ be an open neighborhood of $\po$ which factorizes as $U \simeq U_{\b} \times U_{\n}, U_{\b} \subset \B, U_{\n} \subset \N$ in $(\b,\n)$ coordinates.
    Assume that there exist smooth functions
    \begin{align}
        F: U_{\b} \longrightarrow \R, \qquad G: U_{\n} \longrightarrow \R, \qquad b: U_{\b} \longrightarrow U_{\n}
    \end{align}
    such that $G$ is strictly convex, $\n - b(\b) \in U_{\n}$, and the quadratic criterion $Q = \frac{1}{2} \left\langle M, \Omi M \right\rangle$ satisfies
    \begin{align} \label{eq:Q_repr}
        Q = \frac{1}{2} \left\langle M, \Omi M \right\rangle = F(\b) + G(\n - b(\b)).
    \end{align}
    Moreover, assume that $\gq$ is positive definite on $U$.
    Then the orthogonalized score satisfies
    \begin{align}
        \Por_Q = \dd F,
    \end{align}
    and, in particular, $\ca_{\xi} \Por_Q = 0$ holds for all $\xi \in \Gamma(U,\V)$ on $U$.
\end{proposition}
\begin{proof}
    The form (\ref{eq:Q_repr}) gives $\gqee = \ca \dd G$ and $\gqte(\xi,\chi) = -(\ca \dd G)(\xi, \dd b(\chi))$ which, gives the horizontal lift via (\ref{eq:horizontal_lift})
    \begin{align}
        \h(\chi) = \chi + \dd b(\chi).
    \end{align}
    The claim now follows from the definition of the orthogonal score
    \begin{equation}
        \begin{aligned}
        \langle \Por_Q, \chi \rangle &= \langle \dd Q, \h(\chi) \rangle = \langle \dd F - \dd G \dd b, \chi \rangle + \langle  \dd G, \dd b(\chi) \rangle \\
        &= \langle \dd F , \chi \rangle.
        \end{aligned}
    \end{equation}
\end{proof}
\begin{remark}
    The representation $Q = F(\b) + G(\n - b(\b))$ is closely related to the normal form of exactly orthogonal Hessian geometries.
    Indeed, as established in Lemma \ref{lemma:global_orthogonality}, the vanishing of the Amari-Chentsov tensor $C$ on $\Gamma(U,\V \otimes \HH \otimes \V)$ characterizes exact nuisance orthogonality.
    This condition is equivalent to the invariance of the vertical metric along horizontal leaves, cf. Remark \ref{rmk:const_gee},
    \begin{align}
        \left. \frac{\partial \gqee}{\partial \b} \right|_{\z} = 0,
    \end{align}
    where $\z = \dd_{\n}Q$.
    Since
    \begin{align}
        \frac{\partial \n}{\partial \z} = \gqeen
    \end{align}
    the inverse coordinate transformation has the form $\n(\b,\z)=b(\b)+\kappa(\z)$, and integrating $\z = \dd_{\n}Q$ then yields the relation (\ref{eq:Q_repr}).
    Thus the representation used in Proposition \ref{prop:Om_deformation} locally characterizes the exactly orthogonal Hessian geometries.
    The proposition therefore provides a constructive interpretation of this normal form. Rather than imposing the vanishing of the mixed cubic tensor directly, one may seek a weighting tensor satisfying the algebraic condition $\left\langle M, \Omi M \right\rangle = 2F(\b) + 2G(\n - b(\b))$.
    This avoids the computation of higher derivatives of $\Omi$.
    Although the existence of a smooth, positive-definite solution is not guaranteed for arbitrary moment maps, the algebraic formulation provides an alternative to solving differential conditions for exact orthogonality.
    This approach avoids the explicit computation of $C$ while preserving the Hessian structure and its natural decomposition into horizontal target and vertical dual nuisance displacements.
\end{remark}

The preceding propositions describe three complementary approaches to exact global Neyman orthogonalization.
The first preserves the original Hessian geometry and compensates for the accumulated vertical score displacement through an endpoint-dependent linear operator.
The second modifies the loss function more generally, seeking a Hessian geometry whose mixed cubic-tensor components vanish identically.
The third uses the additional freedom provided by the tensor $\Om$ in the quadratic GMM criterion to fine-tune the geometry.
While such exact constructions are likely to face challenges in applications, they provide the geometric background and mechanisms on which near-exact global debiasing can be based by approximating or learning either the family of operators $\A_p$ or the solutions to the differential equation (\ref{eq:R_PDE}).\\

The Hessian geometry of orthogonalization based on $L$-function provides mathematically clean results on finite displacement and response theory and on approaches to globalization.
It is based on the information-geometric interplay of the dual affine coordinate systems with the Hessian metric tensor.
In the following, we discuss how these results transfer to the geometry induced by the moment-sensitivity $\gm$ conditions presented in Section \ref{sec:M_local}.

\subsection{Global aspects of the moment-induced geometry} \label{sec:global_m}

In Section \ref{sec:m_induced_scores}, we have worked out how Neyman orthogonalization can be achieved based on the horizontal lift of target tangent spaces, and its adjoint action on moment-induced scores.
We have discussed that there are two potential choices of a Riemannian metric.
The case of the quadratic criterion $Q = \frac{1}{2} \left\langle M, \Omi M \right\rangle$ with the metric $\gq = \ca \dd Q$ is a special case of the geometry developed in this section thus far whenever $\gq$ is positive definite.
The case of the moment-sensitivity geometry with the metric $\gm = [\dd M]^* \Omi\dd M$ is, however, more complex because the existence of dual nuisance coordinates is not satisfied in general (although the dual connection $\ca^*$ does exist).
For this reason, the clean horizontal-vertical splitting used throughout the section is not applicable.
However, it is possible to recover an extended version of Lemma \ref{lemma:Por_evolution} and Theorem \ref{thm:displacement_2} which form the basis for the understanding of the geometric control of finite errors.
In the end of Section \ref{sec:m_induced_scores}, it was discussed that the failure of the metric $\gm$ being equal to the covariant derivative $\ca \mu$ of the score $\mu = [\dd M]^* \Omi M$ is a drawback of the $\gm$-induced geometry.
We denote this defect by
\begin{align}
    \DM = \ca \mu - \gm
\end{align}
and formulate the extension of Lemma \ref{lemma:Por_evolution} as follows.
\begin{lemma}[Transport of the moment-induced orthogonal score] \label{lemma:Por_evolutio_M}
    Let $\gamma: [0,1] \longrightarrow \PO$ be a smooth curve on the probability manifold, and let $\b_t = \pi(\gamma(t))$.
    The transport equation for the orthogonal score along the curve is
    \begin{align} \label{eq:por_transport_M}
        \ca_{\dot{\gamma}(t)} \Por_M = \gm (\h(\dot{\b}_t), \h(\cdot)) + \DM(\dot{\gamma}(t),\h(\cdot)) - C^M(\dot{\gamma}(t),\h(\cdot),w),
    \end{align}
    where $\h$ is the $\gm$-horizontal lift of $T\B$ and
    \begin{align}
         C^M = \ca \gm, \qquad w = \gmeen \mu_{\n}, \qquad \mu_{\n} = [\dd_{\n} M]^* \Omi M.
    \end{align}
\end{lemma}
\begin{proof}
    The proof is analogous to the proof of Lemma \ref{lemma:Por_evolution}.
    Recalling the definition $\Por_M = \h^*(\mu)$, the additional term $\DM(\dot{\gamma}(t),\h(\cdot))$ appears by expanding to the first term in $\langle \ca_{\dot{\gamma}(t)} \Por_M , \chi \rangle = (\ca_{\dot{\gamma}(t)} \mu)(\h(\chi)) + \mu (\ca_{\dot{\gamma}(t)} \h(\chi))$ using $\ca \mu = \gm + \DM$.
\end{proof}
\noindent Analogously to Theorem \ref{thm:displacement_2}, this lemma allows us to geometrically quantify the finite displacement of the target estimator caused by an error in nuisance estimation in terms of geometry.
\begin{theorem}[Finite target displacement for moment-induced geometry]
\label{thm:displacement_3}
For a fixed nuisance parameter $\n_1$, assume that the estimating equation $\Por_M(\b,\n_1) = 0$ admits a solution $\b_1$ and denote $p_1 = (\b_1,\n_1)$.
Also let $\po = (\b_0,\n_0)$ be the truth.
Assume that the horizontal lift $\gh:[0,1] \longrightarrow \PO$ of the affine target segment $\b_t = \b_0 + t\db, \db = \b_1 - \b_0$ exists and denote its endpoint by $r_1 = \gh(1)$.
Let $\gv: [0,1] \longrightarrow \PO$ be any smooth vertical curve from $r_1$ to $p_1$.
Then the finite target displacement satisfies
\begin{equation} \label{eq:displacement_3}
    \begin{aligned}
            \b_1 - \b_0 = \Sigma^{-1} \Bigg[ &\int_0^1 \left( C^M(\dot\gamma_H,\h(\cdot),w_t) - \DM(\dot\gamma_H,\h(\cdot)) \right) \dd t \\
    +&\int_0^1 \left( C^M(\dot\gamma_V,\h(\cdot),w_t) - \DM(\dot\gamma_V,\h(\cdot)) \right) \dd t \Bigg],
    \end{aligned}
\end{equation}
where $w = \gmeen [\dd_{\n} M]^* \Omi M$ and $\Sigma^{-1}: T_{\b}^* \B \longrightarrow T_{\b} \B$ is inverse of the averaged Schur complement
\begin{align}
    \Sigma(v,w) := \int_0^1 \gm_{\gh(t)}(\h(v),\h(w)) \dd t,
\end{align}
with the integration carried out the identification of the tangent and cotangent spaces along the curve via the affine connection $\ca$.
Moreover, the orthogonalized score at $r_1$ admits the integral representation
\begin{align}
\Por_M(r_1) = \int_0^1 \bigl(C^M(\dot\gamma_V,h(\cdot),w) - \DM (\dot\gamma_V,\h(\cdot))
\bigr)\dd t.
\end{align}
\end{theorem}
\begin{proof}
    This follows directly by applying Lemma \ref{lemma:Por_evolutio_M} to the curves $\gh$ and $\gv$, and using $\Por_M(p_1) = 0$.
    The invertibility of $\Sigma$ follows from the positive definiteness of the averaged Schur complement.
\end{proof}

\paragraph{Discussion of the $\gm$-induced geometry}

Note that Theorem \ref{thm:displacement_3} gives an exact identity for the finite displacement of the target estimator and an invertible averaged Schur complement along the horizontal curve.
However, in contrast to Theorem \ref{thm:displacement_2}, the identity (\ref{eq:displacement_3}) has both vertical and horizontal contributions as the argument of $\Sigma^{-1}$.
This is because the horizontal curve does not preserve $\mu_{\n} = [\dd_{\n} M]^* \Omi M$, which is the analogue of the dual coordinate $\z = \dd_{\n} L$ in the likelihood-induced case.
Hence, the lack of a dual coordinate system, i.e., a coordinate system for the base of the horizontal foliation, introduces a coupling of the horizontal and vertical errors.
In particular, in the likelihood-induced case we transported the dual nuisance error $\z$ along a horizontal leaf to get decoupled estimates which is more difficult in the moment-sensitivity case.
Moreover, the failure of the existence of a dual coordinate system prevents the existence of the Bregman divergence and hence of the variational structure as described in Section \ref{sec:sub_finite_L}.
However, the advantage is that $\gm$ gives a positive-definite target response without additional defects and Theorem \ref{thm:displacement_3} can be leveraged to provide quadratic nuisance-error bounds as in Section \ref{sec:fin_response}.\\

Finally, we note that the integrability condition $\mu = \dd \Po$ together with the moment condition $M = \dd \Po$ and the choice $\Om = \ca \dd \Po$, cf. Example \ref{example:M}, yields a clean decoupling of nuisance and target displacements and allows a well-behaved dually flat structure on the probability manifold.
The potential $\Po$ plays the role of the (negative) likelihood function and is, from the geometric point of view, preferable to the potential $Q$.

\section{Perspectives: Estimation and infinite-dimensional nuisance spaces} \label{sec:perspectives}

The geometric constructions developed in the preceding sections provide a framework for understanding Neyman orthogonality and the effects of finite nuisance-parameter displacements.
However, their application to statistical estimation raises additional questions, particularly concerning the estimation of geometric structures from observations and the treatment of infinite-dimensional nuisance parameters.
We briefly discuss these two directions, leaving their systematic investigation for future work.

\subsection{Estimation}

The preceding analysis has primarily concerned the population geometry induced by likelihood functions or moment conditions which require the knowledge of the true probability distribution.
The main results in Theorems \ref{thm:displacement_1} and \ref{thm:displacement_2} provided estimates for the displacement of the target estimators, whereby the classical quadratic bounds can be obtained as corollaries, cf. Section \ref{sec:fin_response}.
In statistical applications, however, the corresponding geometric structures are usually not known explicitly and must themselves be estimated from empirical data.
To give the problem a thorough geometrical treatment in the spirit of the presented work, it is natural to consider a moduli space of likelihood-induced information geometries, including empirical geometries.
The base space should be given by the probability measures, and the leaves are the corresponding information geometries.
Such ideas are based on classical work \cite{barndorff1986likelihood} and have recently found renewed interest \cite{sando2019information,grabowska2019lie,nagaoka2026differential}.
From this theoretical point of view, the geometry developed in this work is the geometry of the leaves of the moduli spaces, and the question remains whether a coherent geometry of estimation can be formulated on the whole space.\\

From the practical side, without a moduli space formulation, a model has to be analyzed with respect to which geometric structures can be obtained analytically, which must be learned, and which may be chosen to improve estimation.
Different statistical models provide different amounts of geometric information analytically;
For example, in exponential families, the population Hessian metric may be available explicitly through the log-partition function, even though the position of the profile manifold depends on unknown population moments \cite{nagaoka2026differential}.
In more general likelihood-based or moment-induced geometries, the metric itself may depend on unknown expectations, derivatives of the moment map, or weighting matrices that must be estimated.
In particular, if the dual coordinates or a compatible Hessian potential are known analytically, orthogonalized estimation may be implemented directly in mixed coordinates.
Alternatively, the estimating equation may be interpreted through the restriction of the potential to horizontal leaves, provided the necessary geometric and convexity conditions hold.
The freedom in choosing compatible Hessian structures, and the existence of families of such structures for prescribed metrics \cite{Kito1999}, further motivate the investigation of geometries adapted to particular estimation problems.
The relationship between estimating functions and geometric information has also been investigated from a complementary perspective in the theory of generalized estimation \cite{vos2025generalized}.\\

\subsection{Infinite-dimensional parameter spaces} \label{sec:infinite}

A central motivation for debiased/double machine learning (DML) is the presence of nuisance parameters that are functions rather than finite-dimensional vectors.
Examples include conditional expectations, propensity scores, and other nonparametric components of statistical models \cite{chernozhukov2018double}. Consequently, a comprehensive geometric theory of Neyman orthogonality should accommodate infinite-dimensional nuisance spaces.
The extension of differential geometry to infinite-dimensional manifolds is well established in suitable functional-analytic settings, particularly in the theory of Banach manifolds \cite{lang2012differential}.
In information geometry, foundational constructions include the exponential manifold of probability measures introduced in \cite{pistone1995infinite}, as well as subsequent developments discussed in \cite{ay2017information,newton2018manifolds}.
Dual connections in nonparametric information geometry have been investigated in \cite{grasselli2010dual}, while the infinite-dimensional exponential manifold also admits formulations involving mixed parameterizations and orthogonality \cite{pistone1999exponential}.\\

These developments suggest that the local geometric construction of Neyman orthogonality can be extended beyond finite dimensions.
Suppose that the nuisance parameter belongs to a Banach space and that the parameter manifold admits an appropriate smooth structure.
The vertical distribution can again be identified with the tangent directions associated with nuisance variations.
Given a suitable metric and a continuously complemented vertical distribution, one may define a horizontal lift and construct the corresponding orthogonalized score.
In particular, the local geometric interpretation of Neyman orthogonality through horizontal differentiation does not intrinsically require a finite-dimensional nuisance space.
The essential ingredients are the existence of the relevant derivatives, a suitable horizontal–vertical splitting, and the compatibility conditions needed to establish first-order insensitivity to nuisance perturbations.
This was already investigated almost four decades ago in \cite{AmariKumon1988Estimating}, and is closely related to the local theory from Section \ref{sec:infinitesimal}.\\

However, when moving to the global theory from Section \ref{sec:globalization}, there are several analytical issues which have not yet been fully resolved on the foundational level.
First of all, a positive-definite metric need not induce an isomorphism between the tangent and cotangent spaces.
For instance, the Fisher–Rao metric may be weak, and its associated inverse may fail to exist as a bounded operator.
Consequently, the construction of horizontal lifts through inversion of the vertical metric requires additional assumptions, such as suitable coercivity or closed-range conditions.
Related difficulties and possible finite-dimensional reductions have recently been investigated in \cite{cheng2026approach}.
The existence of dual nuisance coordinates raises further questions.
In the finite-dimensional Hessian setting, the positive definiteness of the vertical metric guarantees local invertibility of the map from primal to dual nuisance coordinates.
In infinite dimensions, the corresponding argument requires an appropriate Banach-space inverse function theorem and, in particular, an isomorphism between the relevant vertical tangent and cotangent spaces.
Such assumptions are not automatic, even when the underlying metric is positive definite.
Nevertheless, the local formulation through horizontal lifts may remain meaningful under weaker assumptions than those required for a complete dual affine structure. In this respect, the horizontal–vertical decomposition developed here is closely related to the treatment of nuisance parameters through geometric orthogonalization in generalized estimation \cite{vos2025generalized}.\\

A further difficulty concerns the global divergence structures used in the variational formulation of finite-displacement theory.
In infinite-dimensional spaces of probability measures, the Kullback–Leibler divergence may fail to be finite between arbitrary pairs of distributions, and differentiability or smoothness may require restrictions on the underlying statistical manifold.
The exponential-manifold construction \cite{pistone1999exponential} provides one approach to controlling these difficulties.
Related work on Gaussian processes demonstrates how alternative divergence constructions, including averaged Kullback–Leibler divergences, can support information-geometric methods when conventional infinite-dimensional formulations encounter such problems \cite{akaho2025information}.\\

For these reasons, the finite-dimensional assumptions adopted in the present work provide a natural setting for developing the global Hessian geometry and its finite-displacement identities.
Extending these constructions to infinite-dimensional nuisance spaces would require a more detailed treatment of the functional-analytic properties of the metric, the existence of horizontal complements and dual coordinates, and the regularity of the associated divergence functions.
At the same time, the local geometric construction of Neyman orthogonality appears sufficiently flexible to admit extensions under suitable assumptions. 

\section{Discussion and Outlook} \label{sec:discussion}

In this work, we have developed an information-geometric framework for Neyman orthogonality in likelihood-based and moment-induced statistical models.
The horizontal–vertical splitting of the parameter manifold provides a geometric interpretation of orthogonalized scores, while the associated transport identities characterize their sensitivity to finite nuisance-parameter displacements.
In particular, the Amari-Chentsov tensor governs higher-order nuisance sensitivity in Hessian geometries, whereas general moment-induced geometries exhibit additional score–metric discrepancies.
Compatible Hessian structures provide a particularly favorable setting, allowing a natural separation of target and dual nuisance displacements and a characterization of exact orthogonality.
These results establish a geometric foundation for investigating nuisance robustness beyond its conventional local formulation.\\

Beyond the statistical questions discussed in the preceding section, several mathematical directions emerge from this framework.
One concerns the relationship between information geometry and large-deviation theory.
Statistical fluctuations are governed by probabilistic structures whose contraction onto moment coordinates may offer further insight into the induced geometries and the role of weighting tensor $\Om$.
In particular, understanding how large-deviation rate functions and their local quadratic approximations interact with geometric orthogonalization could provide an alternative perspective on finite estimation errors.\\

Another direction is the relationship with geometric methods developed in nonequilibrium physics, including gradient-flow structures, thermodynamic inequalities, and convex-analytic approaches to dynamical systems \cite{loutchko2026information,sugie2026convex}.
Such methods may offer additional tools for investigating finite displacements, variational characterizations, and geometric bounds.
More generally, the freedom to construct or deform compatible geometric structures raises questions about their classification and the extent to which statistical and geometric requirements can be reconciled.

\bmhead{Acknowledgments}
DL thanks the lab of Tetsuya J. Kobayashi at the University of Tokyo for its hospitality and for fruitful discussions.
The authors acknowledge the use of ChatGPT (OpenAI) as an AI-assisted tool during the development of this work.
Its use included exploratory mathematical discussions, assistance with derivations and consistency checks, the organization of relevant literature, and the spell-checking of the manuscript.
All mathematical results, arguments, and conclusions remain the responsibility of the authors.

\section*{Declarations}

\bmhead{Funding}

This work was supported by JST, PRESTO Grant Number JPMJPR23J4.

\bmhead{Conflict of interest}
The authors have no conflict of interest to declare.

\bmhead{Code and data availability}
Data sharing is not applicable to this article as no new data was created or analyzed.

\begin{appendices}

\section{Geometric preliminaries}  \label{sec:geom_prelim}

\subsection{(Co)tangent spaces on the probability manifold} \label{sec:cotangent}

For any $p \in \PO$, the $(\b,\n)$-coordinates are used to represent the tangent space $T_p \PO$ as the linear span of the tangent directions along the coordinates
\begin{align}
    T_p \PO := \textrm{span} \left( \left\{\frac{\partial}{\partial \b^i}\right\}_{i=1}^{\dimb} \cup \left\{\frac{\partial}{\partial \n^j}\right\}_{j=1}^{\dimn}  \right),
\end{align}
which gives the decomposition of the tangent space into target and nuisance directions
\begin{align}
    T_p \PO &\simeq T_{\b} \B \oplus T_{\n} \N,
\end{align}
where $T_{\b} \B$ is spanned by the $\frac{\partial}{\partial \b^i}$ and $T_{\n} \N$ by the $\frac{\partial}{\partial \n^j}$.
The tangent bundle $T \PO$ is obtained by gluing the tangent spaces
\begin{align}
     T \PO = \bigsqcup_{p \in \PO} \{p\} \times  T_p \PO.
\end{align}
The manifold $\PO$ naturally induces a manifold structure on $T \PO$.

The cotangent space at $p$ is the dual vector space
\begin{align}
T_p^*\PO := \operatorname{Hom}_{\R}(T_p\PO,\R),
\end{align}
and we write
\begin{align} \label{eq:pairing}
    \langle \cdot , \cdot \rangle_p: T_p^*\PO \times T_p \PO \rightarrow \R
\end{align}
for the canonical pairing.
The canonical dual basis is denoted by $\{ \dd \b^i \}_{i=1}^{\dimb} \cup \{ \dd \n^j \}_{j=1}^{\dimn}$ and satisfies
\begin{align}
    \left\langle \dd \b^i, \frac{\partial}{\partial \b^j} \right\rangle_p &=
    \begin{cases}
    1 & \text{if } i = j \\
    0 & \text{else.}
  \end{cases} \\
    \left\langle \dd \n^i , \frac{\partial}{\partial \n^j}\right\rangle_p &=
    \begin{cases}
    1 & \text{if } i = j \\
    0 & \text{else.}
  \end{cases} \\
  \left\langle \dd \n^j , \frac{\partial}{\partial \b^i}\right\rangle_p &= \left\langle \dd \b^i, \frac{\partial}{\partial \n^j} \right\rangle_p = 0
\end{align}
The product structure of $\PO$ induces the decomposition
\begin{align} \label{label:cotangent_decomposition}
    T^*_p \PO &\simeq T^*_{\b} \B \oplus T^*_{\n} \N,
\end{align}
whereby $T^*_{\b} \B$ and $T^*_{\n} \N$ are spanned by the $\dd \b^i $ and $\dd \n^j$, respectively.
The cotangent bundle $T ^* \PO$ is obtained by gluing the cotangent spaces and equipping it with the manifold structure induced from $\PO$, as in the case of the tangent bundle.\\

We use the symbol $\G(.)$ to denote smooth global sections of a vector bundle on $\PO$.
The smooth global sections of the bundles $T \PO$ and $T^* \PO$ are the vector fields
\begin{align}
\XX(\PP) := \Gamma(T \PO)
\end{align}
and the differential 1-forms
\begin{align}
\OO(\PO) := \Gamma (T^* \PO).
\end{align}
We denote the smooth functions on $\PO$ by $\Cp$.
The canonical pairing $\langle \cdot , \cdot \rangle_p$ extends to a bilinear pairing between differential 1-forms and vector fields
\begin{align} \label{eq:pairing_global}
    \langle \cdot , \cdot \rangle: \OO(\PO) \times \XX(\PP) \longrightarrow \Cp.
\end{align}
Given a smooth function $L \in \Cp$, its exterior derivative gives a differential 1-form $\dd L \in \OO(\PO)$ as
\begin{align}
    \dd L(p) = \sum_i \frac{\partial L}{\partial \b^i}(\b,\n) \dd \b^i + \sum_j \frac{\partial L}{\partial \n^j}(\b,\n) \dd \n^j.
\end{align}
The two summands also give the respective components of the decomposition (\ref{label:cotangent_decomposition}):
\begin{align}
    \dd L(p) = (\dd_{\b} L(\b,\n), \dd_{\n} L(\b,\n))^\t \in T^*_{\b} \B \oplus T^*_{\n} \N.
\end{align}

\subsection{Affine connection and the Hessian metric} \label{sec:connection}

Debiasing and Neyman orthogonality are conditions on tensorial objects which live on the probability manifold $\PO$.
In order to have a clean mathematical treatment, we equip $\PO$ with an affine connection
\begin{align} \label{eq:ca_TP}
    \ca: \XX(\PO) \times \XX(\PO) \longrightarrow \XX(\PO), \quad (X,Y) \mapsto \ca_X Y
\end{align}
which formalizes the parallel transport of the vector field $Y$ along $X$.
It obeys the usual properties\footnote{
The properties are linearity in the first argument and the chain rule in the second argument
\begin{align}
    &\ca_{fX + gY}Z = f\ca_{X}Z + g\ca_YZ,\\
    &\ca_X (Y + Z) = \ca_X Y + \ca_X Z,\\
    &\ca_X(fY) = (Xf) Y + f\ca_X Y
\end{align}
for all $f,g \in \Cp$ and $X,Y,Z \in \XX(\PO)$.
} and is defined in a local coordinate chart $(x^1,\cdots,x^n)$ by the Christoffel symbols $\G_{ij}^k$ via
\begin{align}
    \ca_{\frac{\partial}{\partial x^i}} \frac{\partial}{\partial x^i} = \sum_k \G_{ij}^k  \frac{\partial}{\partial x^k}.
\end{align}
Imposing the Leibniz rule
\begin{align} \label{eq:Leibniz}
    X \langle \o, Y \rangle = \langle \ca_X w, Y \rangle + \langle \o, \ca_X Y \rangle
\end{align}
combined with the natural pairing between vector fields and differential 1-forms induces the map
\begin{align} \label{eq:connection_2tensor}
    \ca : \OO(\PO) \longrightarrow \OO(\PO) \otimes \OO(\PO)
\end{align}
with $\ca \o$ defined via its action on $X,Y \in \XX(\PO)$ as
\begin{align}
    (X,Y) \mapsto \langle \ca_X \o, Y \rangle = X \langle \o, Y \rangle -  \langle \o, \ca_X Y \rangle.
\end{align}
This gives a map to $\OO(\PO) \times \OO(\PO)$, and verifying bilinearity in $(X,Y)$ shows that it descends to $\OO(\PO) \otimes \OO(\PO)$, cf. \cite{lee2018introduction}, Chapter 4.
Note that $\ca$ in (\ref{eq:connection_2tensor}) can equivalently be seen as the transport of differential 1-forms along vector fields, i.e.,
\begin{align} \label{eq:connection_2tensor_alt}
    \ca : \XX(\PO) \times \OO(\PO) \longrightarrow \OO(\PO).
\end{align}

For a smooth function $L \in \Cp$, the Hessian with respect to $\ca$ is given by
$g^L := \ca \dd L \in \OO(\PO) \otimes \OO(\PO)$.
An explicit computation shows its action on vector fields
\begin{align} \label{eq:gl_explicit}
    g^L(X,Y) : = \sum_{i,j}X^i \frac{\partial^2 L}{\partial x^i \partial x^j}Y^j - \sum_{i,j,k} \G^k_{ij} X^i Y^j \frac{\partial L}{\partial x^k}.
\end{align}
In \cite{chernozhukov2018double}, Neyman orthogonality is defined via Gateaux derivatives with respect to affine lines in the nuisance and target coordinates.
This corresponds to the connection being flat in the $(\b,\n)$ coordinates, and we work with this convention in this article.
Moreover, as usual in information and Hessian geometry, we assume that the connection is torsion-free \cite{amari2000methods,shima2007geometry,amari2016information}.
In that case, the Christoffel symbols vanish, $\G_{ij}^k \equiv 0$ in the $(\b,\n)$ coordinates, and the Hessian tensor is given by the Hessian matrix of $L$:
\begin{align} \label{eq:gl}
\setlength{\arraycolsep}{3pt}
\renewcommand{\arraystretch}{1.4}
    g^L =
    \begin{pmatrix}
        \gltt & \glte \\
        \glet & \glee
    \end{pmatrix} :=
    \begin{pmatrix}
        \frac{\partial^2 L}{\partial \b \partial \b} & \frac{\partial^2 L}{\partial \b \partial \n} \\
        \frac{\partial^2 L}{\partial \n \partial \b} & \frac{\partial^2 L}{\partial \n \partial \n}
    \end{pmatrix}
\end{align}
If this Hessian is positive definite for all $p \in \PO$, then it defines a Riemannian metric on the probability manifold.
This is the case when $L$ is strongly convex, for example.
We treat the blocks as maps
\begin{align}
\label{eq:glte}
    &\glte: T_{\n} \N \longrightarrow T^*_{\b} \B \\
\label{eq:glet}
    &\glet: T_{\b} \B \longrightarrow T^*_{\n} \N \\
\label{eq:glee}
    &\glee: T_{\n} \N \longrightarrow T^*_{\n} \N \\
\label{eq:gltt}
    &\gltt: T_{\b} \B \longrightarrow T^*_{\b} \B,
\end{align}
and note the adjunction $\glte = [\glet]^*$.


\end{appendices}




\bibliography{bibliography}

\end{document}